\documentclass[11pt,reqno]{amsart}
\usepackage[a4paper,margin=28mm]{geometry}
\usepackage{amsmath,amssymb,amsthm,mathtools}

\usepackage[OT1]{fontenc}

\usepackage[colorlinks=true,linkcolor=blue,citecolor=blue,urlcolor=blue]{hyperref}

\newtheorem{theorem}{Theorem}[section]
\newtheorem{proposition}[theorem]{Proposition}
\newtheorem{lemma}[theorem]{Lemma}
\newtheorem{corollary}[theorem]{Corollary}
\theoremstyle{remark}
\newtheorem{remark}[theorem]{Remark}
\newcommand{\Ad}{\operatorname{Ad}}
\newcommand{\Sym}{\operatorname{Sym}}
\newcommand{\HH}{\mathbb H}
\newcommand{\ZZ}{\mathbb Z}
\newcommand{\RR}{\mathbb R}
\newcommand{\supp}{\operatorname{supp}}
\newcommand{\GL}{\operatorname{GL}}
\newcommand{\SL}{\operatorname{SL}}

\numberwithin{equation}{section}

\title[Effective QUE on the modular surface]
{Effective quantum unique ergodicity \\ on the modular surface}
\author{Bingrong Huang}
\address{Data Science Institute \& School of Mathematics, Shandong University,
Jinan, Shandong 250100, China}
\curraddr{Department of Mathematics, Princeton University, Fine Hall,
Washington Road, Princeton, NJ 08544, USA}
\email{brhuang@sdu.edu.cn}
\thanks{The author was supported by the Key R\&D Program of Shandong Province,
China (Nos. 2026ZLYS01 and 2026CXPT038) and the Scientific Research Innovation Capability
Support Project for Young Faculty (No. SRICSPYF-ZY2025158).}

\date{\today}
\subjclass[2020]{11F72, 11F66, 11N35, 58J51}
\keywords{Quantum unique ergodicity, Hecke--Maass forms, weak subconvexity,
shifted convolution sums, sieve methods}
\begin{document}
\raggedbottom
\begin{abstract}
\emergencystretch=1em
We prove effective quantitative quantum unique ergodicity for Hecke--Maass cusp forms on the modular surface, with a logarithmic rate and explicit dependence on smooth compactly supported test functions.
The proof combines weak subconvexity bounds for \(L\)-functions
with a bound for shifted convolution sums.
This bound is uniform in the spectral aspect and gives a logarithmic
saving, allowing the
Holowinsky--Soundararajan strategy to be carried out without assuming the
Ramanujan conjecture.
\end{abstract}
\maketitle
\enlargethispage{3pt}
\setcounter{tocdepth}{1}
\tableofcontents

\section{Introduction}

Effective and quantitative forms of equidistribution play an
important role in analytic number theory and quantum chaos.
The quantum unique ergodicity (QUE) conjecture of Rudnick--Sarnak
\cite{RudnickSarnak} predicts that the mass of Laplace eigenfunctions
on compact negatively curved manifolds equidistributes in the
semiclassical limit.
In the arithmetic setting, the landmark work of Lindenstrauss
\cite{Lindenstrauss} and Soundararajan \cite{SoundQUE} established
equidistribution for Hecke--Maass cusp forms on the modular surface.
The problem of obtaining an unconditional rate of convergence in this
setting was noted by Soundararajan
\cite[p.~1530]{SoundQUE}.
We establish an effective quantitative form of this theorem,
with a logarithmic rate and explicit dependence on smooth
compactly supported test functions.

Let $\mathbb{H}=\{x+iy:x\in\mathbb R, y>0\}$ be the upper half plane, and let 
$\SL_2(\ZZ)$ be the modular group. Let
\(\mathbb X=\SL_2(\ZZ)\backslash\HH\) be the modular surface, and let
\(\mathrm{d}\mu(z)=\frac{\mathrm{d}x\,\mathrm{d}y}{y^2}\) be its hyperbolic measure.
We have \(\mu(\mathbb X)=\int_{\mathbb{X}}\mathrm{d}\mu(z)=\frac\pi3\).
Let \(\phi\) be a Hecke--Maass cusp form with
\(\|\phi\|_2^2=\int_{\mathbb X}|\phi(z)|^2\,\mathrm{d}\mu(z)=1\)
and Laplace eigenvalue \(1/4+t_\phi^2\).
Here \(t_\phi>3\) is the spectral parameter of $\phi$.
The measure \(\mathrm{d}\nu_{\phi}=|\phi|^2\,\mathrm{d}\mu\) is a probability
measure. For a bounded measurable function \(\psi\) on \(\mathbb X\), write
\[
 \mu(\psi)=\int_{\mathbb X}\psi(z)\,\mathrm{d}\mu(z),\qquad
 \nu_{\phi}(\psi)=\int_{\mathbb X}\psi(z)|\phi(z)|^2\,\mathrm{d}\mu(z).
\]
Thus \(\frac3\pi\mu(\psi)=\mu(\mathbb X)^{-1}
\int_{\mathbb X}\psi\,\mathrm{d}\mu\) is the normalized hyperbolic average
of \(\psi\).
In this setting, QUE asserts that
\[\nu_{\phi}(\psi)\to \frac3\pi\mu(\psi)\]
for every fixed smooth compactly supported test function \(\psi\)
as the spectral parameter \(t_\phi\) tends to infinity.

Early work on QUE includes equidistribution of Eisenstein
series \cite{LuoSarnakEis,JakobsonEis} and
QUE for CM and dihedral forms obtained using subconvexity bounds for \(L\)-functions
\cite{SarnakCM,LiuYe,BlomerRankin,LLYJNT,LLYIMRP}.
The connection with subconvexity is made explicit by Watson's formula \cite{Watson}: together with the spectral decomposition,
it reduces QUE to suitable subconvexity bounds for Rankin--Selberg
\(L\)-functions. For related conditional results on effective QUE, see
\cite{ThornerQUE,BHMWW,NelsonLocal}.

The breakthrough of Holowinsky--Soundararajan \cite{HS} established
holomorphic QUE by combining weak subconvexity \cite{SoundWeak} with
sieve estimates for shifted convolution sums \cite{HoloMass}.
These two estimates control complementary ranges of the adjoint
\(L\)-values;
see also Sarnak \cite{SarnakSurvey}.
The method has extensions to other arithmetic settings
\cite{MarshallMass,NelsonLevel,NelsonHilbert,NPS} and
quantitative refinements in holomorphic QUE and decorrelation
\cite{LMR,HuangDecor,Wattanawanichkul}.

Holowinsky--Soundararajan \cite[Section~1]{HS} also observed that their method would
yield quantitative QUE for Maass forms under the Ramanujan conjecture.
Holowinsky \cite[equation~(10)]{HoloShift} formulated the corresponding
target for shifted convolution sums. 
We prove an effective logarithmic version for small adjoint values
and combine it with weak subconvexity to carry out this strategy
unconditionally.

For \(\psi\in C_c^\infty(\mathbb X)\), viewed also as an invariant
function on \(\HH\), define
\begin{equation}\label{eq:test-norm}
 \|\psi\|_{C^3}
 :=\sum_{\substack{r,s\ge0\\r+s\le3}}
  \sup_{z=x+iy\in\mathcal F}
  y^{r+s}|\partial_x^r\partial_y^s\psi(z)|,
\end{equation}
where \(\mathcal F=\{z=x+iy\in\HH:|x|\le1/2,\ |z|\ge1\}\)
is the standard fundamental domain. 
%
Our main result is as follows.

\begin{theorem}[Effective quantitative QUE]\label{thm:main}
Uniformly in \(\phi\) and \(\psi\in C_c^\infty(\mathbb X)\),
\begin{equation}\label{eq:main-QUE}
 \Bigl|\nu_{\phi}(\psi)-\frac3\pi\mu(\psi)\Bigr|
 \ll\|\psi\|_{C^3}(\log t_\phi)^{-1/50}.
\end{equation}
\end{theorem}

\begin{remark}\label{rem:ST-exponent}
More generally, if the uniform weak subconvexity bounds
\eqref{eq:WS6}--\eqref{eq:WS3} hold with exponents
\(0<\delta_6,\delta_3\le1\), then the exponent \(1/50\) in
Theorem~\ref{thm:main} can be replaced by
\begin{equation}\label{eq:input-saving}
 \eta=\min\left\{
 \frac{\delta_6^2}{24}\left(1+\frac{\delta_6}{18}\right),
 \frac{\delta_3^2}{16}\right\}.
\end{equation}
Appendix~\ref{sec:uniform-weak-subconvexity} proves these bounds with
\(\delta_6=29/42\) and \(\delta_3=2/3\), for which \(\eta>1/50\).
We use \(1/50\) for simplicity.
\end{remark}

Smooth approximation gives the distribution of mass on fixed domains
and in slowly shrinking balls.

\begin{corollary}[Fixed domains]\label{cor:domains}
Let \(\Omega\subset\mathbb X\) be a fixed relatively compact domain
with piecewise smooth boundary. Then
\begin{equation}\label{eq:domain-QUE}
 \int_\Omega|\phi(z)|^2\,\mathrm{d}\mu(z)
 =\frac3\pi\mu(\Omega)
 +O_\Omega\!\left((\log t_\phi)^{-1/200}\right).
\end{equation}
\end{corollary}

\begin{corollary}[Shrinking balls]\label{cor:shrinking-balls}
Fix a compact set \(\mathcal K\subset\mathbb X\) and
\(0<\beta<1/250\), and let \(r=(\log t_\phi)^{-\beta}\).
Writing \(B(z,r)\) for the hyperbolic ball of radius \(r\) centered
at \(z\), we have, uniformly for \(z\in\mathcal K\) as
\(t_\phi\to\infty\),
\begin{equation}\label{eq:shrinking-ball-QUE}
 \frac{1}{\mu(B(z,r))}
 \int_{B(z,r)}|\phi(w)|^2\,\mathrm{d}\mu(w)
 =\frac3\pi+O_{\mathcal K,\beta}\!\left(
 (\log t_\phi)^{-(1-250\beta)/200}\right).
\end{equation}
\end{corollary}

\begin{remark}[Level aspect]\label{rem:level-aspect}
Our method also extends to primitive Hecke--Maass newforms \(\phi\)
of squarefree level \(N\) and trivial nebentypus.
Their normalized
mass, pushed forward from $\Gamma_0(N)\backslash\mathbb{H}$ to \(\mathbb X\), 
equidistributes against fixed smooth compactly supported test functions on the modular surface 
with an effective logarithmic rate, uniformly as \(N(3+|t_\phi|)\to\infty\).
For prime power levels and bounded spectral parameter, the local
newvector estimates of Nelson--Pitale--Saha \cite{NPS} already yield a power
saving in the depth aspect at a fixed prime.
In this paper, we will restrict the exposition to the level one case.
\end{remark}

Jesse Thorner \cite{ThornerEffectiveQUE}, Peter Zenz \cite{ZenzEffectiveQUE},
and the author each independently obtained
an effective form of quantum unique ergodicity for Hecke--Maass cusp forms
on the modular surface, with a logarithmic saving.
The three of us are currently preparing a joint paper on this problem.

\subsection{Method of proof}
The proof of Theorem~\ref{thm:main}
combines weak subconvexity bounds for \(L\)-functions with estimates
for shifted convolution sums, according to the size of the adjoint value
\(L(1,\Ad\phi)\). Let \(\delta_6\) and \(\delta_3\) be the
exponents in \eqref{eq:WS6} and \eqref{eq:WS3}, respectively.
Watson's formula and the spectral decomposition give the logarithmic
saving \(\min\{\delta_6/2,\delta_3\}-a\) when
\(L(1,\Ad\phi)\ge(\log t_\phi)^{-a}\), where
\(0<a<\min\{\delta_6/2,\delta_3\}\); see Proposition~\ref{prop:large-A}.

The complementary range requires an estimate for shifted convolution sums
of absolute values of Hecke eigenvalues, uniform in the spectral parameter.
Proposition~\ref{prop:shifted} gives such an estimate with an effective
logarithmic saving. To prove it, we organize Holowinsky's sieve argument
\cite{HoloShift,HoloMass} so that the congruence counts are unweighted
(Lemma~\ref{arith:small-moment}) and the moments of the large prime
factors are taken over full intervals (Lemma~\ref{arith:rough-moment}).
After removing an exceptional set (Lemma~\ref{arith:exceptional-set}),
we combine these estimates by applying H\"older's inequality to the entire
remaining sum.

We choose the moment order \(k\) in the range \(4<k<8\). The condition
\(k>4\) gives a sieve moment of order \(k/(k-2)<2\), which can be
controlled by the second moment over primes.
The condition \(k<8\) permits
interpolation with the eighth moment over primes supplied by the symmetric
fourth lift, so the large prime factors contribute only an arbitrarily
small logarithmic loss. An Euler comparison (Lemma~\ref{lem:euler}), together with
a bound as in \cite[remark following Lemma~3]{HS}, retains
the actual value \(L(1,\Ad\phi)\) and yields a logarithmic saving of
order \(a^2\).

The passage from shifted sums to mass equidistribution uses
Holowinsky's unfolding method \cite[Appendix~A]{HoloShift}.
We estimate periods of Poincar\'e series using the Fourier expansion
of \(\phi\) and the bounds for the \(K\)-Bessel function.
To apply these estimates, we insert an incomplete Eisenstein series
into the mass integral.
Soundararajan's cusp bound \cite{SoundQUE}
controls the normalization error, and the Fourier coefficients of the test
function \(\psi\) are summed using three derivatives. This gives quantitative
mass estimates with explicit dependence on \(\|\psi\|_{C^3}\).


\subsection*{Organization of the paper}
Section~\ref{sec:preliminaries} recalls the Fourier expansion and
the relevant \(L\)-functions, and establishes the prime moment bound,
the effective Euler comparison, and bounds for the \(K\)-Bessel function.
Section~\ref{anal:sec-spectral} derives spectral bounds from weak subconvexity,
while Sections~\ref{arith:section} and~\ref{geom:section}
treat shifted convolution sums and the passage to mass equidistribution.
The estimates are combined in Section~\ref{sec:assembly} to prove
Theorem~\ref{thm:main} and Corollaries~\ref{cor:domains}--\ref{cor:shrinking-balls}.
Appendix~\ref{sec:uniform-weak-subconvexity} proves the uniform
weak subconvexity bounds used in Section~\ref{anal:sec-spectral}.

\subsection*{Notation and conventions}
We write \(e(x)=\exp(2\pi ix)\), and use the inner product
\[
 \langle \phi,\psi\rangle
 =\int_{\mathbb X}\phi(z)\overline{\psi(z)}\,\mathrm{d}\mu(z).
\]
We use \(\|\cdot\|_2\) for the \(L^2\) norm, with measure
\(\mathrm{d}\mu\) on \(\mathbb X\) and Lebesgue measure on \(\RR\).
Subscripts on \(\ll\)
and \(O(\cdot)\) indicate dependence of the implied constants,
and \(x\asymp y\) means \(x\ll y\ll x\) for nonnegative \(x,y\).
All implied constants and required lower bounds on \(t_\phi\) are
effectively computable in terms of the stated fixed parameters and data.


\section{Preliminaries}
\label{sec:preliminaries}

We collect the standard inputs and establish the estimates used below.

\subsection{Hecke--Maass cusp forms and \(L\)-functions}
\label{sec:L-functions}

We recall the Fourier normalization of \(\phi\) and the \(L\)-functions
used below. For the standard properties of these \(L\)-functions, see
\cite[Chapter~5]{IwaniecKowalski} and \cite[Section~2]{ST}.

We use the real normalized Hecke eigenvalues
\(\lambda_\phi(n)\) for \(n\ge1\), with \(\lambda_\phi(1)=1\).
The Fourier expansion is
\begin{equation}\label{geom:fourier-convention}
 \phi(z)=\rho_{\phi}(1)\sqrt y
 \sum_{n\ne0}\lambda_\phi(n)
 K_{it_\phi}(2\pi|n|y)e(nx),
\end{equation}
where \(K_{it_\phi}\) is the \(K\)-Bessel function of order \(it_\phi\).
For \(n\ge1\), we have \(\lambda_\phi(-n)=\pm\lambda_\phi(n)\)
according as \(\phi\) is even or odd.

The standard \(L\)-function has the Dirichlet series and Euler product
\[
 L(s,\phi)
 =\sum_{n\ge1}\frac{\lambda_\phi(n)}{n^s}
 =\prod_p\frac{1}{(1-\alpha_pp^{-s})(1-\beta_pp^{-s})},
\]
\nopagebreak
where \(\alpha_p,\beta_p\) are the Satake parameters of \(\phi\) at
\(p\), satisfying \(\alpha_p\beta_p=1\) and
\(\alpha_p+\beta_p=\lambda_\phi(p)\).
We also use the coefficients of its logarithmic derivative:
\begin{equation}\label{prelim:log-derivative-coefficients}
 -\frac{L'}{L}(s,\phi)
 =\sum_{n\ge2}\frac{\Lambda(n)a_\phi(n)}{n^s},\qquad
 a_\phi(p^m)=\alpha_p^m+\beta_p^m,
\end{equation}
where \(\Lambda\) is the von Mangoldt function and
\(a_\phi(n)=0\) when \(n\) is not a prime power.
These coefficients are real, and \(a_\phi(p)=\lambda_\phi(p)\).
Euler products and Dirichlet series identities in this subsection
are understood initially for \(\Re s\) sufficiently large.

The adjoint lift $\Ad \phi$ of $\phi$ is the
symmetric square lift of Gelbart--Jacquet \cite{GelbartJacquet}, and
\[
 L(s,\Ad\phi)
 =\prod_p\frac{1}{(1-\alpha_p^2p^{-s})(1-p^{-s})(1-\beta_p^2p^{-s})}.
\]
It is cuspidal in the level one setting. We have the identities
\[
 L(s,\phi\times\phi)=\zeta(s)L(s,\Ad\phi)
 =\zeta(2s)\sum_{n\ge1}\frac{\lambda_\phi(n)^2}{n^s}.
\]

The condition \(\|\phi\|_2=1\) gives
\begin{equation}\label{geom:rho-normalization}
 |\rho_{\phi}(1)|^2=\frac{2\cosh(\pi t_\phi)}{L(1,\Ad\phi)}.
\end{equation}
Indeed, let \(E(z,s)\) be the standard Eisenstein series. Unfolding
\(\langle E(\cdot,s),|\phi|^2\rangle\) and taking residues at \(s=1\) gives
\[
 |\rho_{\phi}(1)|^2\frac{\pi}{4\cosh(\pi t_\phi)}
 \frac{L(1,\Ad\phi)}{\zeta(2)}=\frac3\pi,
\]
since \(\operatorname*{Res}_{s=1}E(z,s)=3/\pi\).
The gamma factors are
\begin{align*}
 L_\infty(s,\Ad\phi)
 &=\Gamma_{\RR}(s)\Gamma_{\RR}(s+2it_\phi)\Gamma_{\RR}(s-2it_\phi),\\
 L_\infty(s,\phi\times\phi)
 &=\Gamma_{\RR}(s)L_\infty(s,\Ad\phi),
\end{align*}
where \(\Gamma_{\RR}(s)=\pi^{-s/2}\Gamma(s/2)\).
The completed $L$-functions satisfy
\begin{align*}
 \Lambda(s,\Ad\phi)
 &=L_\infty(s,\Ad\phi)L(s,\Ad\phi)=\Lambda(1-s,\Ad\phi),\\
 \Lambda(s,\phi\times\phi)
 &=L_\infty(s,\phi\times\phi)L(s,\phi\times\phi)
   =\Lambda(1-s,\phi\times\phi).
\end{align*}
The functions \(s(s-1)\Lambda(s,\phi\times\phi)\) and
\(\Lambda(s,\Ad\phi)\) are entire of order one, while
\(\Lambda(s,\phi\times\phi)\) has simple poles at \(s=0,1\).

Let \(\{\phi_j\}\) be an orthonormal basis of Hecke--Maass cusp forms
on \(\mathbb X\), with spectral parameters \(t_j\).
The same conventions apply to these forms.
The Rankin--Selberg \(L\)-function of $\Ad\phi$ and $\phi_j$ is
\[
 L(s,\Ad\phi\times\phi_j)
 =\prod_p\prod_{r=0}^{2}
 \frac{1}{
 (1-\alpha_p^{2-r}\beta_p^r\alpha_{j,p}p^{-s})
 (1-\alpha_p^{2-r}\beta_p^r\beta_{j,p}p^{-s})},
\]
where \(\alpha_{j,p},\beta_{j,p}\) are the Satake parameters of
\(\phi_j\), with \(\alpha_{j,p}\beta_{j,p}=1\) and
\(\alpha_{j,p}+\beta_{j,p}=\lambda_{\phi_j}(p)\).
The archimedean parameters of \(\Ad\phi\) are \(0,\pm2it_\phi\).
For even \(\phi_j\), those of \(\Ad\phi\times\phi_j\) are
\(i(2r t_\phi\pm t_j)\), \(r=-1,0,1\).
For the \(L\)-functions in the spectral argument we use the analytic conductors
\begin{align*}
 \mathfrak C(\Ad\phi\times\phi_j)
 &:=(3+|t_j|)^2(3+|2t_\phi+t_j|)^2(3+|2t_\phi-t_j|)^2,\\
 \mathfrak C(\Ad\phi,t)
 &:=(3+|t|)(3+|2t_\phi+t|)(3+|2t_\phi-t|),\qquad t\in\RR.
\end{align*}

The symmetric fourth \(L\)-function of $\phi$ is
\[
 L(s,\Sym^4\phi)
 =\prod_p\prod_{r=0}^{4}
  \bigl(1-\alpha_p^{4-r}\beta_p^r p^{-s}\bigr)^{-1}.
\]
Kim \cite{KimSym4} proved that \(\Sym^4\phi\) is automorphic on
\(\GL_5\). It is cuspidal in the level one setting
\cite{KimShahidiCusp,RamakrishnanWang}, and is unitary and self-dual.
The Rankin--Selberg convolution
\(L(s,\Sym^4\phi\times\Sym^4\phi)\) has archimedean parameters
\(2ir t_\phi\), for \(-4\le r\le4\), with multiplicity \(5-|r|\).
Its analytic conductor is therefore
\begin{equation}\label{arith:sym4-conductor}
 \mathfrak C(\Sym^4\phi\times\Sym^4\phi)
 :=\prod_{r=-4}^{4}(3+2|r|t_\phi)^{5-|r|}
 \asymp t_\phi^{20}.
\end{equation}
This \(L\)-function has a simple pole at \(s=1\). Its Euler factors give
\begin{equation}\label{arith:sym4-log-derivative}
\begin{aligned}
 -\frac{L'}{L}(s,\Sym^4\phi\times\Sym^4\phi)
 &=\sum_p\sum_{m\ge1}
   \frac{\left|\sum_{r=0}^4\alpha_p^{m(4-r)}\beta_p^{mr}\right|^2
         \log p}{p^{ms}}\\
 &=\sum_p\sum_{m\ge1}
   \frac{|a_\phi(p^m)^4-3a_\phi(p^m)^2+1|^2\log p}{p^{ms}}.
\end{aligned}
\end{equation}
The Dirichlet series converges absolutely for \(\Re s>1\) and
has nonnegative coefficients.

\subsection{Eighth moment estimates}

The Kim--Sarnak bound \cite[Appendix~2]{KimSym4} gives
\begin{equation}\label{arith:kim-sarnak}
 |\lambda_\phi(p^j)|\le (j+1)p^{j\theta},\qquad \theta=\frac7{64}.
\end{equation}

\begin{lemma}\label{arith:prime-eight}
For \(0<\eta\le1\), we have
\begin{equation}\label{arith:eighth-prime-power-moment}
 \sum_p\sum_{m\ge1}
 \frac{|a_\phi(p^m)|^8\log p}{p^{m(1+\eta)}}
 \ll\eta^{-1}+\log t_\phi.
\end{equation}
Moreover, uniformly for \(x\ge2\),
\begin{equation}\label{arith:eighth-moment}
 \sum_{p\le x}\frac{|\lambda_\phi(p)|^8\log p}{p}
 \ll \log x+\log t_\phi.
\end{equation}
For \(2\le y\le x\), we also have
\begin{equation}\label{arith:eighth-moment-unweighted}
 \sum_{y<p\le x}\frac{|\lambda_\phi(p)|^8}{p}
 \ll\frac{\log x+\log t_\phi}{\log y}.
\end{equation}
\end{lemma}

\begin{proof}
Applying the logarithmic derivative estimate of Soundararajan and Thorner
\cite[Lemma~2.3]{ST} to \(\Sym^4\phi\), and using
\eqref{arith:sym4-conductor}, we obtain, for \(0<\eta\le1\),
\[
 -\frac{L'}{L}(1+\eta,\Sym^4\phi\times\Sym^4\phi)
 \le\eta^{-1}+10\log t_\phi+O(1).
\]
For every real \(u\),
\[
 |u|^8\le256\bigl(1+|u^4-3u^2+1|^2\bigr).
\]
Indeed the bound is immediate for \(|u|\le2\), while for
\(|u|\ge2\) one has \(u^4-3u^2+1\ge u^4/4\).
Applying this polynomial inequality termwise in
\eqref{arith:sym4-log-derivative}, we obtain
\begin{align*}
 \sum_p\sum_{m\ge1}
 \frac{|a_\phi(p^m)|^8\log p}{p^{m(1+\eta)}}
 &\le256\left(-\frac{\zeta'}{\zeta}(1+\eta)
       -\frac{L'}{L}(1+\eta,\Sym^4\phi\times\Sym^4\phi)\right)\\
 &\ll\eta^{-1}+\log t_\phi,
\end{align*}
which proves \eqref{arith:eighth-prime-power-moment}.

Now take \(\eta=1/(1+\log x)\). Since \(p^\eta\le e\) for
\(p\le x\), positivity and \eqref{arith:eighth-prime-power-moment}
give
\begin{align*}
 \sum_{p\le x}\frac{|\lambda_\phi(p)|^8\log p}{p}
 &\le e\sum_p\sum_{m\ge1}
       \frac{|a_\phi(p^m)|^8\log p}{p^{m(1+\eta)}}\\
 &\ll\eta^{-1}+\log t_\phi\ll\log x+\log t_\phi.
\end{align*}
This proves \eqref{arith:eighth-moment}. Finally,
\(\log p\ge\log y\) for \(p>y\), so \eqref{arith:eighth-moment} gives
\[
 \sum_{y<p\le x}\frac{|\lambda_\phi(p)|^8}{p}
 \le\frac1{\log y}
       \sum_{p\le x}\frac{|\lambda_\phi(p)|^8\log p}{p}
 \ll\frac{\log x+\log t_\phi}{\log y},
\]
which proves \eqref{arith:eighth-moment-unweighted}.
\end{proof}

\subsection{A comparison with the adjoint value}
\label{sec:euler}

Goldfeld--Hoffstein--Lieman \cite{HL} give effective absolute constants \(c_0,c_1>0\) such that
\begin{equation}\label{eq:euler-real-zf}
 L(\sigma,\Ad\phi)\ne0\quad(1-c_0/\log t_\phi\le\sigma\le1),
 \qquad L(1,\Ad\phi)\ge c_1/\log t_\phi,
\end{equation}
for all sufficiently large \(t_\phi\).
We have the following lemma.
%

\begin{lemma}\label{lem:euler}
For \(t_\phi\) sufficiently large, we have 
\begin{align}
 \sum_{p\le t_\phi}\frac{\lambda_\phi(p)^2}{p}
 &\le\log L(1,\Ad\phi)+\log\log t_\phi+O(1),\label{eq:euler-short}\\
 L(1+1/\log t_\phi,\Ad\phi)&\asymp L(1,\Ad\phi).\label{eq:edge-relative}
\end{align}
\end{lemma}

\begin{proof}
We first prove \eqref{eq:edge-relative}. For \(\Re s>1\), the Euler
product gives
\begin{equation}\label{eq:euler-rs-positive}
 -\frac{L'}{L}(s,\phi\times\phi)=\sum_p\sum_{j\ge1}
     |\alpha_p^j+\beta_p^j|^2(\log p)p^{-js}.
\end{equation}
In particular, \(-L'/L(\sigma,\phi\times\phi)\ge0\) for real \(\sigma>1\).
Standard Rankin--Selberg theory, as recalled in \cite[Section 2]{ST},
gives absolute convergence in this half-plane.
The logarithmic derivative of the Hadamard product for the completed
\(L\)-functions in Section~\ref{sec:L-functions}, as in
\cite[equation (3.3)]{ST}, gives for real \(\sigma>1\)
\begin{align}
 Z_{\Ad\phi}(\sigma)
 &=\frac{L'}{L}(\sigma,\Ad\phi)
    +\frac{L_\infty'}{L_\infty}(\sigma,\Ad\phi),
    \label{eq:euler-hadamard-G}\\
 Z_{\phi\times\phi}(\sigma)
 &=\frac{L'}{L}(\sigma,\phi\times\phi)
    +\frac{L_\infty'}{L_\infty}(\sigma,\phi\times\phi)
    +\frac1\sigma+\frac1{\sigma-1},\label{eq:euler-hadamard-F}
\end{align}
\nopagebreak
where
\nopagebreak
\begin{align*}
 Z_{\Ad\phi}(\sigma)
 &=\sum_{\substack{\rho=\beta+i\gamma\\\Lambda(\rho,\Ad\phi)=0}}
       \frac{\sigma-\beta}{(\sigma-\beta)^2+\gamma^2},\\
 Z_{\phi\times\phi}(\sigma)
 &=\sum_{\substack{\rho=\beta+i\gamma\\\Lambda(\rho,\phi\times\phi)=0}}
       \frac{\sigma-\beta}{(\sigma-\beta)^2+\gamma^2}.
\end{align*}
The zeros are counted with multiplicity and lie in \(0\le\beta\le1\).

Stirling's formula for the logarithmic derivative of \(\Gamma\)
gives an absolute constant \(C\) such that, uniformly for
\(1\le\sigma\le2\),
\begin{align*}
 \left|\frac{L_\infty'}{L_\infty}(\sigma,\Ad\phi)\right|
 &\le C\log t_\phi,\\
 \frac{L_\infty'}{L_\infty}(\sigma,\phi\times\phi)+\frac1\sigma
 &\le C\log t_\phi.
\end{align*}
Consequently positivity in \eqref{eq:euler-rs-positive} implies
\begin{equation}\label{eq:euler-positive-zero-bound}
 0\le Z_{\phi\times\phi}(\sigma)\le\frac1{\sigma-1}+C \log t_\phi
 \qquad(1<\sigma\le2).
\end{equation}

We first exclude zeros near \(s=1\). Choose a fixed
\[
 0<c_*\le\min\left\{\frac1{100},\frac{c_0}{2},
                         \frac1{100(C+1)}\right\},
 \qquad \eta=\frac{c_*}{\log t_\phi}.
\]
If \(L(s,\Ad\phi)\) had a nonreal zero \(\rho=\beta+i\gamma\) with
\(\beta\ge1-\eta\) and \(|\gamma|\le\eta\), it and its conjugate
would be zeros of \(L(s,\phi\times\phi)\). Each contributes at least
\(4/(26\eta)\) to \(Z_{\phi\times\phi}(1+4\eta)\), since
\(4\eta\le1+4\eta-\beta\le5\eta\).
Their total is at least \(4/(13\eta)\). This contradicts
\eqref{eq:euler-positive-zero-bound}, because
\[
 \frac4{13}-\frac14=\frac3{52}>Cc_*.
\]
The real zeros of \(L(s,\Ad\phi)\) in this rectangle are already excluded by
\eqref{eq:euler-real-zf}. We have therefore proved
\begin{equation}\label{eq:euler-small-rectangle}
 L(s,\Ad\phi)\ne0\qquad
 \left(\Re s\ge1-\eta,\quad |\Im s|\le\eta\right).
\end{equation}
For real part greater than one this also follows from the Euler
product.

The identity
\[
 \Lambda(s,\phi\times\phi)=\Gamma_{\RR}(s)\zeta(s)\Lambda(s,\Ad\phi)
\]
shows that every zero of \(\Lambda(s,\Ad\phi)\) is a zero of
\(\Lambda(s,\phi\times\phi)\), with at least the same multiplicity.
The only poles of \(\Gamma_{\RR}(s)\zeta(s)\) are at zero and one, where
\(\Lambda(s,\Ad\phi)\) is nonzero by
\eqref{eq:euler-real-zf} and the functional equation. Hence
\begin{equation}\label{eq:euler-base-zero-bound}
 Z_{\Ad\phi}(\sigma_0)\le Z_{\phi\times\phi}(\sigma_0)\le(1+C)\log t_\phi,
\end{equation}
where \(\sigma_0=1+1/\log t_\phi\).

Fix \(1\le\sigma\le\sigma_0\) and a zero \(\rho=\beta+i\gamma\)
of \(\Lambda(s,\Ad\phi)\). The ratio of its kernels at \(\sigma\)
and \(\sigma_0\) is
\[
 \frac{a}{a+d}\frac{(a+d)^2+\gamma^2}{a^2+\gamma^2},
\]
where \(a=\sigma-\beta\) and \(d=\sigma_0-\sigma\).
If \(|\gamma|<\eta\), \eqref{eq:euler-small-rectangle} gives
\(a\ge\eta\). The ratio is at most
\((a+d)/a\le1+c_*^{-1}\). If \(|\gamma|\ge\eta\), use
\(0\le a/(a+d)\le1\) and \(d\le1/\log t_\phi\) to bound it by
\[
 1+\frac{2ad+d^2}{a^2+\gamma^2}
 \le1+\frac d{|\gamma|}+\frac{d^2}{\gamma^2}
 \le1+c_*^{-1}+c_*^{-2}.
\]
The middle inequality uses \(a^2+\gamma^2\ge2a|\gamma|\).
It is also valid if \(a=0\). Thus every kernel is bounded by a
fixed multiple of its value at
\(\sigma_0\). Summing these nonnegative terms and using
\eqref{eq:euler-base-zero-bound}, we obtain
\[
 Z_{\Ad\phi}(\sigma)\ll \log t_\phi\qquad(1\le\sigma\le\sigma_0).
\]
The positive sum at \(\sigma_0\) is finite by the Hadamard identity,
so the termwise domination also justifies convergence at the endpoints.
Equation \eqref{eq:euler-hadamard-G} and the gamma bound now imply
\[
 \left|\frac{L'}{L}(\sigma,\Ad\phi)\right|\ll \log t_\phi
       \qquad(1\le\sigma\le\sigma_0).
\]
The real logarithm of \(L(\sigma,\Ad\phi)\) is well defined on this
interval. Integrating across its length \(1/(\log t_\phi)\) gives
\[
 |\log L(\sigma_0,\Ad\phi)-\log L(1,\Ad\phi)|\ll1.
\]
This proves \eqref{eq:edge-relative}.

We now prove \eqref{eq:euler-short}. Rewriting
\eqref{eq:euler-hadamard-F}, and using \(Z_{\phi\times\phi}(\sigma_0)\ge0\)
and the gamma bound, gives directly
\[
 \sum_{p\le t_\phi}\frac{\lambda_\phi(p)^2\log p}{p}
 \le e\left(-\frac{L'}{L}(\sigma_0,\phi\times\phi)\right)
 \le e(1+C)\log t_\phi
 \ll \log t_\phi.
\]
Here \(p^{\sigma_0-1}\le e\) for \(p\le t_\phi\), and the discarded
terms are nonnegative. Since
\(1-p^{1-\sigma_0}\le(\sigma_0-1)\log p\), it follows that
\begin{equation}\label{eq:euler-undamping}
\begin{aligned}
 0&\le\sum_{p\le t_\phi}\frac{\lambda_\phi(p)^2}{p}
       -\sum_{p\le t_\phi}\frac{\lambda_\phi(p)^2}{p^{\sigma_0}}
 \le(\sigma_0-1)\sum_{p\le t_\phi}
       \frac{\lambda_\phi(p)^2\log p}{p}\ll1.
\end{aligned}
\end{equation}
Integrating \eqref{eq:euler-rs-positive} from \(\sigma_0\) to infinity
and retaining the prime terms gives
\begin{equation}\label{eq:euler-damped-bound}
\begin{aligned}
 \sum_p\frac{\lambda_\phi(p)^2}{p^{\sigma_0}}
 &\le\log L(\sigma_0,\phi\times\phi)\\
 &=\log\zeta(\sigma_0)+\log L(\sigma_0,\Ad\phi)\\
 &=\log\log t_\phi+\log L(1,\Ad\phi)+O(1).
\end{aligned}
\end{equation}
The last equality follows from \eqref{eq:edge-relative} and
\(\log t_\phi\le\zeta(\sigma_0)\le1+\log t_\phi\).
Since the prime summands are nonnegative,
\eqref{eq:euler-undamping} and \eqref{eq:euler-damped-bound}
prove \eqref{eq:euler-short}.
\end{proof}

\subsection{Estimates for the \(K\)-Bessel function}
\label{sec:bessel-estimates}

We record the estimates needed in Section~\ref{geom:section}.

\begin{lemma}\label{lem:bessel-estimates}
For \(0<x\le t_\phi/2\),
\begin{equation}\label{geom:bessel-small}
 K_{it_\phi}(x)^2 
 \ll\frac1{t_\phi\cosh(\pi t_\phi)}.
\end{equation}
For every \(R_0>1\), uniformly in \(y_0>0\) and integers \(m,n\ge1\),
\begin{equation}\label{geom:bessel-dyadic}
 \int_{y_0}^{R_0y_0}
 |K_{it_\phi}(2\pi my)K_{it_\phi}(2\pi ny)|\,\frac{\mathrm{d}y}{y}
 \ll_{R_0}\frac1{t_\phi\cosh(\pi t_\phi)}.
\end{equation}
For every \(x>0\),
\begin{equation}\label{prelim:bessel-decay}
 |K_{it_\phi}(x)|\le\sqrt{\frac\pi{2x}}e^{-x}.
\end{equation}
\end{lemma}

\begin{proof}
The modified Bessel equation \cite[(10.25.1)]{DLMF} gives
\[
 \frac{\mathrm{d}\mathcal E_\phi}{\mathrm{d}\log x}
 =-2x^2K_{it_\phi}(x)^2\le0,
\]
where
\[
 \mathcal E_\phi(x)=x^2K_{it_\phi}'(x)^2+
 (t_\phi^2-x^2)K_{it_\phi}(x)^2.
\]
The power series for \(I_\nu\) and the relation between \(I_\nu\)
and \(K_\nu\) \cite[(10.25.2) and (10.27.4)]{DLMF} give, as \(x\to0^+\),
\[
 K_{it_\phi}(x)
 =\frac{\Gamma(it_\phi)}2(x/2)^{-it_\phi}
  +\frac{\Gamma(-it_\phi)}2(x/2)^{it_\phi}+O_{t_\phi}(x^2).
\]
Differentiating the convergent series termwise and substituting
into \(\mathcal E_\phi\), we obtain by the gamma reflection formula
\[
 \mathcal E_\phi(0+)
 =t_\phi^2|\Gamma(it_\phi)|^2
 =\frac{\pi t_\phi}{\sinh(\pi t_\phi)}.
\]
For \(0<x\le t_\phi/2\), it follows that
\[
 K_{it_\phi}(x)^2
 \le\frac{\mathcal E_\phi(x)}{t_\phi^2-x^2}
 \le\frac{4\mathcal E_\phi(0+)}{3t_\phi^2},
\]
which proves \eqref{geom:bessel-small}.

To prove \eqref{geom:bessel-dyadic}, we use the identity
\begin{equation}\label{geom:bessel-mass}
 \int_0^\infty K_{it_\phi}(x)^2\,\mathrm{d}x
 =\frac{\pi^2}{4\cosh(\pi t_\phi)}.
\end{equation}
It follows by taking \(s=1\) in the Mellin transform identity
\cite[p.~228]{IwaniecSpectral}
\[
 \int_0^\infty K_{it_\phi}(x)^2x^{s-1}\,\mathrm{d}x
 =\frac{2^{s-3}}{\Gamma(s)}
   \Gamma(s/2)^2\Gamma(s/2+it_\phi)\Gamma(s/2-it_\phi)
 \qquad(\Re s>0).
\]
For \(n\le t_\phi/(4\pi R_0y_0)\), \eqref{geom:bessel-small} gives
\[
 \int_{y_0}^{R_0y_0}K_{it_\phi}(2\pi ny)^2\,\frac{\mathrm{d}y}{y}
 \ll\frac{\log R_0}{t_\phi\cosh(\pi t_\phi)}.
\]
For larger \(n\), \eqref{geom:bessel-mass} gives
\begin{align*}
 \int_{y_0}^{R_0y_0}K_{it_\phi}(2\pi ny)^2\,\frac{\mathrm{d}y}{y}
 &\le\frac1{2\pi n y_0}\int_0^\infty K_{it_\phi}(x)^2\,\mathrm{d}x\\
 &=\frac{\pi}{8n y_0\cosh(\pi t_\phi)}
   \ll_{R_0}\frac1{t_\phi\cosh(\pi t_\phi)}.
\end{align*}
Thus, uniformly in \(n\ge1\),
\begin{equation}\label{prelim:bessel-square}
 \int_{y_0}^{R_0y_0}K_{it_\phi}(2\pi ny)^2\,\frac{\mathrm{d}y}{y}
 \ll_{R_0}\frac1{t_\phi\cosh(\pi t_\phi)}.
\end{equation}
Cauchy--Schwarz applied to \eqref{prelim:bessel-square} at the
frequencies \(m\) and \(n\) proves \eqref{geom:bessel-dyadic}.

Finally, we use the integral representation
\cite[(10.32.9)]{DLMF}
\[
 K_{it_\phi}(x)=\int_0^\infty e^{-x\cosh u}\cos(t_\phi u)\,\mathrm{d}u
 \qquad(x>0).
\]
Since \(\cosh u\ge1+u^2/2\),
\[
 |K_{it_\phi}(x)|\le K_0(x)
 \le e^{-x}\int_0^\infty e^{-xu^2/2}\,\mathrm{d}u
 =\sqrt{\frac\pi{2x}}e^{-x},
\]
which proves \eqref{prelim:bessel-decay}.
\end{proof}


\section{Soundararajan's approach}
\label{anal:sec-spectral}

\subsection{Weak subconvexity}
\label{sec:weak-subconvexity}

The theorem of Soundararajan and Thorner \cite{ST} gives weak
subconvexity for the \(L\)-values below. We use the following uniform bounds.

\begin{lemma}\label{lem:weak-subconvexity}
For level one Hecke--Maass cusp forms \(\phi,\phi_j\) and
\(t\in\RR\), the estimates
\begin{align}
 |L(1/2,\Ad \phi\times\phi_j)|
 &\ll_{\delta_6} \mathfrak C(\Ad \phi\times\phi_j)^{1/4}
       \bigl(\log \mathfrak C(\Ad \phi\times\phi_j)\bigr)^{-\delta_6},
       \label{eq:WS6}\\
 |L(1/2+it,\Ad \phi)|
 &\ll_{\delta_3} \mathfrak C(\Ad \phi,t)^{1/4}
       \bigl(\log \mathfrak C(\Ad \phi,t)\bigr)^{-\delta_3}
       \label{eq:WS3}
\end{align}
hold with
\begin{equation}\label{eq:weak-delta}
 \delta_6=\frac{29}{42},\qquad \delta_3=\frac23,
\end{equation}
uniformly for \(|t_j|\le t_\phi^{1/4}\) and
\(|t|\le t_\phi^{1/4}\), respectively, for sufficiently large \(t_\phi\).
\end{lemma}

\begin{proof}
See Appendix~\ref{sec:uniform-weak-subconvexity}.
\end{proof}

In the following argument, \(\delta_3,\delta_6>0\) may be any exponents
for which \eqref{eq:WS6}--\eqref{eq:WS3} hold with the stated effective
uniformity.

\subsection{Spectral coefficients}

The following lemma controls the dependence on the test function
in the spectral expansion.

\begin{lemma}\label{lem:spectral-coefficients}
For every \(\psi\in C_c^\infty(\mathbb X)\), we have
\begin{equation}\label{anal:spectral-energy}
\begin{aligned}
 \sum_j&(5/4+t_j^2)^3|\langle\psi,\phi_j\rangle|^2
 +\frac1{4\pi}\int_\RR(5/4+t^2)^3
 |\langle\psi,E(\cdot,1/2+it)\rangle|^2\,\mathrm{d}t
 \ll\|\psi\|_{C^3}^2
\end{aligned}
\end{equation}
and
\begin{equation}\label{anal:weighted-spectral-sum}
\begin{aligned}
 \sum_j&(3+|t_j|)|\langle\psi,\phi_j\rangle|
 +\frac1{4\pi}\int_\RR(3+|t|)
 |\langle\psi,E(\cdot,1/2+it)\rangle|\,\mathrm{d}t
 \ll\|\psi\|_{C^3}.
\end{aligned}
\end{equation}
The implied constants are absolute.
\end{lemma}

\begin{proof}
For the positive hyperbolic Laplacian
\(\Delta=-y^2(\partial_x^2+\partial_y^2)\), put
\(u=(1+\Delta)\psi\). Then
\begin{align*}
 \langle u,\phi_j\rangle
 &=(5/4+t_j^2)\langle\psi,\phi_j\rangle,\\
 \langle u,E(\cdot,1/2+it)\rangle
 &=(5/4+t^2)\langle\psi,E(\cdot,1/2+it)\rangle.
\end{align*}
The eigenvalue equations and integration by parts also give
\begin{align*}
 \langle\Delta u,\phi_j\rangle
 &=(1/4+t_j^2)\langle u,\phi_j\rangle,\\
 \langle\Delta u,E(\cdot,1/2+it)\rangle
 &=(1/4+t^2)\langle u,E(\cdot,1/2+it)\rangle.
\end{align*}
Applying Parseval's identity \cite[Chapter~15]{IwaniecKowalski}
to \(\Delta u\) and \(u\), and using \(\Delta1=0\), we obtain
\begin{align*}
 \langle\Delta u,u\rangle
 &=\sum_j(1/4+t_j^2)|\langle u,\phi_j\rangle|^2
 +\frac1{4\pi}\int_\RR(1/4+t^2)
 |\langle u,E(\cdot,1/2+it)\rangle|^2\,\mathrm{d}t.
\end{align*}
Adding the Parseval formula for \(\|u\|_2^2\) and substituting
the spectral coefficients of \(u\) gives
\begin{multline}\label{anal:parseval-energy-identity}
 \|u\|_2^2+\langle\Delta u,u\rangle-\frac3\pi|\mu(u)|^2
 \\
 =
 \sum_j(5/4+t_j^2)^3|\langle\psi,\phi_j\rangle|^2
 +\frac1{4\pi}\int_\RR(5/4+t^2)^3
 |\langle\psi,E(\cdot,1/2+it)\rangle|^2\,\mathrm{d}t.
\end{multline}

Green's first identity on a truncated
fundamental domain gives
\begin{equation}\label{anal:green-identity}
\begin{aligned}
 \langle\Delta u,u\rangle
 &=-\int_{\mathcal F}(\partial_x^2u+\partial_y^2u)\overline u\,
       \mathrm{d}x\,\mathrm{d}y\\
 &=\int_{\mathcal F}
       \left(|\partial_xu|^2+|\partial_yu|^2\right)\,
       \mathrm{d}x\,\mathrm{d}y\\
 &=\int_{\mathcal F}y^2
       \left(|\partial_xu|^2+|\partial_yu|^2\right)\,\mathrm{d}\mu(z).
\end{aligned}
\end{equation}
The vertical sides are paired by \(z\mapsto z+1\), and the two
circular arcs by \(z\mapsto-1/z\). On paired sides, the values of
\(u\) agree and the outward normal derivatives are negatives of one another,
so the boundary integrals cancel. The top boundary term vanishes
for a sufficiently high truncation, since \(u\) is compactly supported.

Expanding \(u=\psi-y^2(\partial_x^2\psi+\partial_y^2\psi)\)
and its first derivatives gives
\[
 |u|+y|\partial_xu|+y|\partial_yu|\ll\|\psi\|_{C^3},
\]
because \(u\), \(y\partial_xu\), and \(y\partial_yu\) are fixed
linear combinations of \(y^{r+s}\partial_x^r\partial_y^s\psi\)
with \(r+s\le3\). Therefore
\begin{equation}\label{anal:test-function-energy}
\begin{aligned}
 \|u\|_2^2
 &+\int_{\mathcal F}y^2
   \left(|\partial_xu|^2+|\partial_yu|^2\right)\,\mathrm{d}\mu(z)
   \ll\|\psi\|_{C^3}^2.
\end{aligned}
\end{equation}
Combining \eqref{anal:parseval-energy-identity}, \eqref{anal:green-identity},
and \eqref{anal:test-function-energy} gives \eqref{anal:spectral-energy}.

The Weyl bound \(\#\{j:|t_j|\le B\}\ll1+B^2\) implies
\[
 \sum_j\frac{(3+|t_j|)^2}{(5/4+t_j^2)^3}
 +\frac1{4\pi}\int_\RR\frac{(3+|t|)^2}{(5/4+t^2)^3}\,\mathrm{d}t\ll1.
\]
Cauchy--Schwarz and \eqref{anal:spectral-energy} now give
\eqref{anal:weighted-spectral-sum}.
\end{proof}

\subsection{The spectral estimate}

Combining Lemmas~\ref{lem:weak-subconvexity} and~\ref{lem:spectral-coefficients},
we obtain the following estimate.

\begin{proposition}\label{prop:large-A}
With \(\delta_3,\delta_6\) as above, for every
\(\psi\in C_c^\infty(\mathbb X)\),
\begin{equation}\label{anal:large-A-general}
 \Big|\nu_{\phi}(\psi)-\frac3\pi\mu(\psi)\Big|
 \ll_{\delta_3,\delta_6}\|\psi\|_{C^3}
 \left(\frac{(\log t_\phi)^{-\delta_6/2}+(\log t_\phi)^{-\delta_3}}
 {L(1,\Ad\phi)}+t_\phi^{-1/4}\right).
\end{equation}
\end{proposition}

\begin{proof}
The spectral expansion gives
\[
 \psi(z)=\frac3\pi\mu(\psi)+\sum_jc_j\phi_j(z)
 +\frac1{4\pi}\int_\RR c(t)E(z,1/2+it)\,\mathrm{d}t,
\]
where \(c_j=\langle\psi,\phi_j\rangle\) and
\(c(t)=\langle\psi,E(\cdot,1/2+it)\rangle\).
Pairing this \(L^2\) expansion with \(|\phi|^2\in L^2(\mathbb X)\)
and using \(\|\phi\|_2=1\), we obtain
\begin{equation}\label{anal:spectral-pairing}
\begin{aligned}
 \nu_\phi(\psi)-\frac3\pi\mu(\psi)
 &=\sum_jc_j\langle\phi_j,|\phi|^2\rangle
 +\frac1{4\pi}\int_\RR
 c(t)\langle E(\cdot,1/2+it),|\phi|^2\rangle\,\mathrm{d}t.
\end{aligned}
\end{equation}
We split the sum and integral according as \(|t_j|\) and \(|t|\)
are at most \(t_\phi^{1/4}\) or larger.
In the first range, the conductors satisfy
\begin{align}
 \mathfrak C(\Ad\phi\times\phi_j)
 &\asymp t_\phi^4(3+|t_j|)^2,\label{anal:conductor-six}\\
 \mathfrak C(\Ad\phi,t)
 &\asymp t_\phi^2(3+|t|).\label{anal:conductor-three}
\end{align}
Their logarithms are comparable to \(\log t_\phi\), so
\eqref{eq:WS6}--\eqref{eq:WS3} give
\begin{align}
 |L(1/2,\Ad\phi\times\phi_j)|
 &\ll_{\delta_6} t_\phi(1+|t_j|)^{1/2}(\log t_\phi)^{-\delta_6},
 \label{anal:low-L6}\\
 |L(1/2+it,\Ad\phi)|
 &\ll_{\delta_3} t_\phi^{1/2}(1+|t|)^{1/4}(\log t_\phi)^{-\delta_3}.
 \label{anal:low-L3}
\end{align}

For even \(\phi_j\), Watson's formula \cite[Theorem~3]{Watson} gives
\[
 |\langle\phi_j,|\phi|^2\rangle|
 \ll\mathcal R(t_\phi,t_j)
 \frac{|L(1/2,\phi_j)L(1/2,\Ad\phi\times\phi_j)|^{1/2}}
 {L(1,\Ad\phi)L(1,\Ad\phi_j)^{1/2}},
\]
where
\[
 \mathcal R(t_\phi,t)=
 \left|\frac{
 \Gamma(1/4+i(t_\phi+t/2))\Gamma(1/4+i(t_\phi-t/2))
 \Gamma(1/4+it/2)^2}
 {\Gamma(1/2+it_\phi)^2\Gamma(1/2+it)}\right|.
\]
Stirling's formula gives
\begin{equation}\label{anal:gamma}
 \mathcal R(t_\phi,t)\ll t_\phi^{-1/2}(1+|t|)^{-1/2},
 \qquad |t|\le t_\phi^{1/4}.
\end{equation}
Indeed, \(|t_\phi\pm t/2|\asymp t_\phi\), and the exponential
factors in the ratio cancel because
\(|t_\phi+t/2|+|t_\phi-t/2|=2t_\phi\).

The convexity bound and \eqref{eq:euler-real-zf}, applied to
\(\phi_j\), give
\[
 |L(1/2,\phi_j)|\ll(3+|t_j|)^{3/4},\qquad
 L(1,\Ad\phi_j)^{-1}\ll\log(3+|t_j|).
\]
Together with \eqref{anal:low-L6} and \eqref{anal:gamma}, these imply
\begin{equation}\label{anal:discrete-period}
 |\langle\phi_j,|\phi|^2\rangle|
 \ll_{\delta_6}(3+|t_j|)L(1,\Ad\phi)^{-1}(\log t_\phi)^{-\delta_6/2},
 \qquad |t_j|\le t_\phi^{1/4}.
\end{equation}
For odd \(\phi_j\), the period is zero by the reflection symmetry
of \(|\phi|^2\).

For the standard Eisenstein series, unfolding gives
\[
 |\langle E(\cdot,1/2+it),|\phi|^2\rangle|
 =\frac{\sqrt\pi}{2}\mathcal R(t_\phi,t)
 \frac{|\zeta(1/2+it)L(1/2+it,\Ad\phi)|}
 {L(1,\Ad\phi)|\zeta(1+2it)|}.
\]
The formula extends continuously to \(t=0\), where the reciprocal
zeta factor vanishes. Classical bounds for the zeta
function, \eqref{anal:low-L3}, and \eqref{anal:gamma} yield
\begin{equation}\label{anal:continuous-period}
 |\langle E(\cdot,1/2+it),|\phi|^2\rangle|
 \ll_{\delta_3}(3+|t|)L(1,\Ad\phi)^{-1}(\log t_\phi)^{-\delta_3},
 \qquad |t|\le t_\phi^{1/4}.
\end{equation}

Combining \eqref{anal:discrete-period} and
\eqref{anal:continuous-period} with \eqref{anal:weighted-spectral-sum}
gives
\begin{multline}\label{anal:low-spectrum}
 \sum_{|t_j|\le t_\phi^{1/4}}|c_j|\,
       |\langle\phi_j,|\phi|^2\rangle| 
 +\frac1{4\pi}\int_{|t|\le t_\phi^{1/4}}|c(t)|\,
       |\langle E(\cdot,1/2+it),|\phi|^2\rangle|\,\mathrm{d}t\\
 \ll_{\delta_3,\delta_6}\|\psi\|_{C^3}
 \frac{(\log t_\phi)^{-\delta_6/2}+(\log t_\phi)^{-\delta_3}}
 {L(1,\Ad\phi)}.
\end{multline}

For the terms with \(|t_j|>t_\phi^{1/4}\) and \(|t|>t_\phi^{1/4}\),
Cauchy--Schwarz and Parseval give
\begin{equation}\label{anal:high-spectrum}
\begin{aligned}
\sum_{|t_j|>t_\phi^{1/4}}&|c_j| |\langle\phi_j,|\phi|^2\rangle| 
  +\frac1{4\pi}\int_{|t|>t_\phi^{1/4}}|c(t)|\,
       |\langle E(\cdot,1/2+it),|\phi|^2\rangle|\,\mathrm{d}t\\
 &\le\left(\sum_{|t_j|>t_\phi^{1/4}}|c_j|^2
       +\frac1{4\pi}\int_{|t|>t_\phi^{1/4}}|c(t)|^2\,\mathrm{d}t\right)^{1/2}
       \||\phi|^2\|_2\\
 &\ll\left(t_\phi^{-3/2}\|\psi\|_{C^3}^2\right)^{1/2}
       \||\phi|^2\|_2
 \ll t_\phi^{-3/4}\|\psi\|_{C^3}\|\phi\|_\infty
 \ll t_\phi^{-1/4}\|\psi\|_{C^3}.
\end{aligned}
\end{equation}
Here \eqref{anal:spectral-energy} applies because the weights
\((5/4+t_j^2)^3\) and \((5/4+t^2)^3\) are at least
\(t_\phi^{3/2}\) on the respective tails.
Also, \(\||\phi|^2\|_2\le\|\phi\|_\infty\) follows from \(\|\phi\|_2=1\).
The last inequality uses \(\|\phi\|_\infty\ll t_\phi^{1/2}\), a
consequence of Iwaniec--Sarnak \cite{IwaniecSarnak}.

Finally, \eqref{anal:spectral-pairing}, \eqref{anal:low-spectrum},
and \eqref{anal:high-spectrum} give
\[
 \left|\nu_\phi(\psi)-\frac3\pi\mu(\psi)\right|
 \ll_{\delta_3,\delta_6}\|\psi\|_{C^3}
 \left(\frac{(\log t_\phi)^{-\delta_6/2}+(\log t_\phi)^{-\delta_3}}
 {L(1,\Ad\phi)}+t_\phi^{-1/4}\right),
\]
which is \eqref{anal:large-A-general}.
\end{proof}


\section{The shifted convolution sums}
\label{arith:section}

For \(N\ge1\) and a nonzero integer \(h\), define the shifted convolution sum
\[
 S_h(N):=\sum_{\substack{1\le n\le N\\n+h\ge1}}
              |\lambda_\phi(n)\lambda_\phi(n+h)|.
\]
We prove the following bound for \(S_h(N)\).

\begin{proposition}\label{prop:shifted}
Fix \(0<a<1\), \(4<k<8\), \(\varepsilon,\tau>0\), and
\(0<\varepsilon_0\le1/2\).
If \(L(1,\Ad\phi)\le (\log t_\phi)^{-a}\), then, for sufficiently
large \(t_\phi\), uniformly for
\(t_\phi^{1-\varepsilon_0}\le N\le t_\phi^{1+\varepsilon_0}\) and
\(0<|h|\le N\),
\begin{equation}\label{arith:shifted-bound}
 S_h(N)\ll_{a,k,\varepsilon,\tau,\varepsilon_0}
       N L(1,\Ad\phi)(1+|h|)^\tau (\log t_\phi)^{-\mathcal F_k(a)+\varepsilon},
\end{equation}
where
\begin{equation}\label{eq:F-k}
 \mathcal F_k(a)=\frac{2(k-2)}k
 \left(1-(1-a)^{k/(2(k-2))}\right)-a.
\end{equation}
Moreover,
\begin{equation}\label{arith:F-lower}
 \mathcal F_k(a)\ge\frac{k-4}{4(k-2)}a^2>0.
\end{equation}
\end{proposition}

Proposition~\ref{prop:shifted} gives an effective logarithmic form of
the estimate proposed in \cite[equation~(10)]{HoloShift}, in the stated
range of the adjoint value, with uniformity for logarithmically growing
shifts. Its proof reorganizes Holowinsky's sieve method
\cite{HoloShift,HoloMass}: after removing integers for which the product
of the small prime parts is too large, we apply H\"older's inequality
to the entire remaining sum before fixing these parts. This separates
moment bounds over full intervals from an unweighted sieve. Finally,
Lemma~\ref{lem:euler} relates the sieve estimate to \(L(1,\Ad\phi)\).

\subsection{Moments over large primes}

We keep the parameters and the range of \(N\) in
Proposition~\ref{prop:shifted}, and first assume \(1\le h\le N\).
Set
\begin{equation}\label{arith:parameters}
 z=t_\phi^{1/(4000\log\log t_\phi)}.
\end{equation}
We take \(t_\phi\) sufficiently large that \(z\ge2\).
Applying \eqref{arith:eighth-moment-unweighted} with \(x=2N\)
and \(y=z\) gives
\begin{equation}\label{arith:H8}
 \sum_{z<p\le2N}\frac{|\lambda_\phi(p)|^8}{p}
 \ll\frac{\log(2N)+\log t_\phi}{\log z}
 \ll_{\varepsilon_0}\log\log t_\phi.
\end{equation}
Mertens' estimate also gives
\begin{equation}\label{arith:H0}
 \sum_{z<p\le2N}\frac1p
 =\log\frac{\log(2N)}{\log z}+O(1)
 \ll_{\varepsilon_0}\log(2+\log\log t_\phi).
\end{equation}
H\"older's inequality now yields
\begin{equation}\label{arith:Hk}
\begin{aligned}
 \sum_{z<p\le2N}\frac{|\lambda_\phi(p)|^k}{p}
 &\le\left(\sum_{z<p\le2N}\frac{|\lambda_\phi(p)|^8}{p}\right)^{k/8}
       \left(\sum_{z<p\le2N}\frac1p\right)^{1-k/8}
 \ll_{k,\varepsilon_0}R_k(t_\phi),
\end{aligned}
\end{equation}
where
\[
 R_k(t_\phi):=(\log\log t_\phi)^{k/8}
 \bigl(\log(2+\log\log t_\phi)\bigr)^{1-k/8}.
\]
For every fixed \(k<8\), we have
\(R_k(t_\phi)=o(\log\log t_\phi)\).

\subsection{A moment bound over integers}

Put
\[
 \mathcal P=\{p\le z:p\nmid h\},\qquad
 a_{\mathcal P}(n)=\prod_{p\in\mathcal P}p^{v_p(n)}.
\]
Multiplicativity gives
\begin{equation}\label{arith:UV}
 |\lambda_\phi(n)|=f(n)g(n),
\end{equation}
where
\[
 f(n)=|\lambda_\phi(a_{\mathcal P}(n))|,
 \qquad g(n)=|\lambda_\phi(n/a_{\mathcal P}(n))|.
\]
The two arguments are coprime. The factor \(g(n)\) accounts for
primes exceeding \(z\) and primes dividing \(h\).

\begin{lemma}\label{arith:rough-moment}
Fix \(4<k<8\) and \(\tau>0\). For sufficiently large \(t_\phi\),
\begin{equation}\label{arith:MV}
 M_g:=\sum_{n\le2N}g(n)^k
 \ll_{k,\tau,\varepsilon_0}
 Nh^\tau\exp\bigl(C_{k,\varepsilon_0}R_k(t_\phi)\bigr).
\end{equation}
\end{lemma}

\begin{proof}
Divisor counting gives
\begin{align}\label{arith:divisor-majorant}
 M_g
 &\le\sum_{\substack{d\le2N\\p\mid d\Rightarrow p\notin\mathcal P}}
 |\lambda_\phi(d)|^k\left\lfloor\frac{2N}{d}\right\rfloor
 \le2N\prod_{\substack{p\le2N\\p\notin\mathcal P}}
 \left(1+\sum_{j\ge1}\frac{|\lambda_\phi(p^j)|^k}{p^j}\right).
\end{align}
For each \(n\), the divisor \(d=n/a_{\mathcal P}(n)\) contributes
\(g(n)^k\) to the divisor sum; all other terms are nonnegative.

To estimate the higher prime powers, first suppose that
\(|\lambda_\phi(p)|\le2\). Then the
roots of \(X^2-\lambda_\phi(p)X+1\) lie on the unit circle and
\(|\lambda_\phi(p^j)|\le j+1\). Otherwise the roots are real with
the same sign, and their moduli are at most
\(\min\{|\lambda_\phi(p)|,p^\theta\}\), with \(\theta=7/64\)
as in \eqref{arith:kim-sarnak}. Relabel the roots so that
\(|\alpha_p|\ge|\beta_p|\). For \(j\ge2\), we have \(jk>8\), so
\[
\begin{aligned}
 |\lambda_\phi(p^j)|^k
 &=\left|\sum_{\ell=0}^j\alpha_p^{j-\ell}\beta_p^\ell\right|^k
 \le(j+1)^k|\alpha_p|^8|\alpha_p|^{jk-8}
 \le(j+1)^k|\lambda_\phi(p)|^8p^{(jk-8)\theta}.
\end{aligned}
\]
Combining the two cases gives
\[
 |\lambda_\phi(p^j)|^k
 \le(j+1)^k\bigl(1+|\lambda_\phi(p)|^8p^{(jk-8)\theta}\bigr).
\]
Since \(1-k\theta>1/8\), summing over \(j\ge2\) gives
\begin{equation}\label{arith:prime-powers}
 \sum_{j\ge2}\frac{|\lambda_\phi(p^j)|^k}{p^j}
 \ll_k p^{-2}+|\lambda_\phi(p)|^8p^{-2+(2k-8)\theta}.
\end{equation}
Using \eqref{arith:H8} and \(1-(2k-8)\theta>1/8\), we obtain
\begin{align}\label{arith:rough-prime-powers}
 \sum_{z<p\le2N}\sum_{j\ge2}
       \frac{|\lambda_\phi(p^j)|^k}{p^j}
 &\ll_k z^{-1}+z^{-1+(2k-8)\theta}
          \sum_{z<p\le2N}\frac{|\lambda_\phi(p)|^8}{p}\notag\\
 &\ll_{k,\varepsilon_0}z^{-1}+(\log\log t_\phi) z^{-1+(2k-8)\theta}=o(1).
\end{align}
Together with \eqref{arith:Hk}, this controls all factors with
\(p>z\).

For a prime $p$ dividing \(h\), the pointwise bound
\eqref{arith:kim-sarnak} yields
\[
 1+\sum_{j\ge1}
        \frac{|\lambda_\phi(p^j)|^k}{p^j}
 \le1+C_kp^{-(1-k\theta)}.
\]
Choose \(P_{k,\tau}\) so large that
\(C_kp^{-(1-k\theta)}\le\tau\log p\) whenever
\(p\ge P_{k,\tau}\). Then
\[
 \prod_{p\mid h}\left(1+\sum_{j\ge1}
       \frac{|\lambda_\phi(p^j)|^k}{p^j}\right)
 \le C_{k,\tau}\prod_{\substack{p\mid h\\p\ge P_{k,\tau}}}p^\tau
 \le C_{k,\tau}h^\tau.
\]
The finite product over \(p<P_{k,\tau}\) is bounded by
\eqref{arith:kim-sarnak}. Combining this estimate with
\eqref{arith:divisor-majorant}, \eqref{arith:Hk}, and
\eqref{arith:rough-prime-powers} proves \eqref{arith:MV}.
\end{proof}

\subsection{Removing the exceptional set}

Define
\[
 \mathcal G:= \left\{ 1\le n\le N:
          a_{\mathcal P}(n)a_{\mathcal P}(n+h)\le t_\phi^{1/100}\right\}.
\]
We first bound the contribution of the complement.

\begin{lemma}\label{arith:exceptional-set}
If \(L(1,\Ad\phi)\le (\log t_\phi)^{-a}\), then
\begin{equation}\label{arith:bad-bound}
 \sum_{\substack{1\le n\le N\\n\notin\mathcal G}}
       |\lambda_\phi(n)\lambda_\phi(n+h)|
 \ll_{a,\varepsilon_0}N L(1,\Ad\phi)(\log t_\phi)^{-8}.
\end{equation}
\end{lemma}

\begin{proof}
Write \(a_z(n)=\prod_{p\le z}p^{v_p(n)}\). If
\(n\notin\mathcal G\), at least one of
\(a_z(n),a_z(n+h)\) exceeds \(t_\phi^{1/200}\).
The Rankin--Selberg identity in Section~\ref{sec:L-functions} shows
that the coefficient of \(n^{-s}\) in \(L(s,\phi\times\phi)\) is
\[
 \sum_{d^2\mid n}|\lambda_\phi(n/d^2)|^2\ge|\lambda_\phi(n)|^2.
\]
Moreover, for \(\Re s>1\),
\[
 \log L(s,\phi\times\phi)
 =\sum_p\sum_{j\ge1}\frac{|\alpha_p^j+\beta_p^j|^2}{jp^{js}},
 \qquad 0\le|\alpha_p^j+\beta_p^j|^2\le4p^{2j\theta}.
\]
Put \(\sigma=1+1/\log t_\phi\). For sufficiently large
\(t_\phi\), we have \(1/\log z\le1/8\).
Rankin's trick gives
\[
 \boldsymbol1_{a_z(n)>t_\phi^{1/200}}
 \le t_\phi^{-1/(200\log z)}a_z(n)^{1/\log z}.
\]
Hence, by positivity,
\begin{align}\label{arith:exceptional-rankin}
 E_2&:=\sum_{\substack{n\le2N\\a_z(n)>t_\phi^{1/200}}}|\lambda_\phi(n)|^2
 \notag\\
 &\le(2N)^\sigma t_\phi^{-1/(200\log z)}
       \sum_{n\ge1}\frac{|\lambda_\phi(n)|^2a_z(n)^{1/\log z}}{n^\sigma}
 \notag\\
 &\le(2N)^\sigma t_\phi^{-1/(200\log z)}L(\sigma,\phi\times\phi)
       \prod_{p\le z}\frac{L_p(\sigma-1/\log z,\phi\times\phi)}
                         {L_p(\sigma,\phi\times\phi)}.
\end{align}
Here \(L_p\) denotes the Euler factor at \(p\); all these factors
converge, and
\[
\begin{aligned}
 &\log\prod_{p\le z}
       \frac{L_p(\sigma-1/\log z,\phi\times\phi)}
            {L_p(\sigma,\phi\times\phi)}
 =\sum_{p\le z}\sum_{j\ge1}
       \frac{|\alpha_p^j+\beta_p^j|^2}{j}
       p^{-j\sigma}(p^{j/\log z}-1).
\end{aligned}
\]
Since \(p^{1/\log z}\le e\), Lemma~\ref{lem:euler} bounds
the contribution from \(j=1\) by
\[
 (e-1)\sum_{p\le z}\frac{|\lambda_\phi(p)|^2}{p}
 \le(e-1)(\log L(1,\Ad\phi)+\log\log t_\phi)+O(1)
 \le(e-1)(1-a)\log\log t_\phi+O(1).
\]
The terms with \(j\ge2\) contribute at most the convergent series
\[
 4\sum_p\sum_{j\ge2}\frac{p^{-21j/32}}j,
\]
since \(1-1/8-2\theta=21/32\).
By \eqref{eq:edge-relative},
\[
 L(\sigma,\phi\times\phi)
 =\zeta(\sigma)L(\sigma,\Ad\phi)
 \ll L(1,\Ad\phi)\log t_\phi.
\]
Also \((2N)^\sigma\ll_{\varepsilon_0}N\) throughout the stated
range of \(N\). Since
\(t_\phi^{-1/(200\log z)}=(\log t_\phi)^{-20}\), we conclude that
\begin{equation}\label{arith:exceptional-second}
 E_2\ll_{a,\varepsilon_0}N L(1,\Ad\phi)(\log t_\phi)^{-19+(e-1)(1-a)}.
\end{equation}
The coefficient bound for \(L(s,\phi\times\phi)\), applied
without the small prime weight, gives
\begin{equation}\label{arith:second-moment-crude}
 M_2:=\sum_{n\le2N}|\lambda_\phi(n)|^2
       \le(2N)^\sigma L(\sigma,\phi\times\phi)
       \ll_{\varepsilon_0}N L(1,\Ad\phi)\log t_\phi.
\end{equation}
Applying Cauchy--Schwarz to the two exceptional events and using
\eqref{arith:exceptional-second} and \eqref{arith:second-moment-crude},
we obtain
\begin{align*}
 \sum_{\substack{1\le n\le N\\n\notin\mathcal G}}
 |\lambda_\phi(n)\lambda_\phi(n+h)|
 &\le2(E_2M_2)^{1/2}\\
 &\ll_{a,\varepsilon_0}N L(1,\Ad\phi)
       (\log t_\phi)^{-9+(e-1)(1-a)/2}\\
 &\ll_{a,\varepsilon_0}N L(1,\Ad\phi)(\log t_\phi)^{-8}.
\end{align*}
This proves \eqref{arith:bad-bound}.
\end{proof}

\subsection{The small prime sieve}

\begin{lemma}\label{arith:small-moment}
Fix \(4<k<8\) and \(\tau>0\). For sufficiently large \(t_\phi\),
\begin{equation}\label{arith:MU}
 M_f:=\sum_{n\in\mathcal G}(f(n)f(n+h))^{k/(k-2)}
 \ll_{k,\tau,\varepsilon_0}Nh^\tau
 \exp\left(2\sum_{p\le z}\frac{|\lambda_\phi(p)|^{k/(k-2)}-1}{p}\right).
\end{equation}
\end{lemma}

\begin{proof}
We first group the terms of \(M_f\) according to the values of
\(a_{\mathcal P}(n)\) and \(a_{\mathcal P}(n+h)\).
These values are coprime, since every prime in \(\mathcal P\)
is coprime to \(h\). Thus
\begin{equation}\label{arith:small-grouping}
 M_f=\sum_{\substack{r,s\ge1,\ rs\le t_\phi^{1/100}\\
                       (r,s)=1,\ p\mid rs\Rightarrow p\in\mathcal P}}
       |\lambda_\phi(r)\lambda_\phi(s)|^{k/(k-2)}
       \sum_{\substack{1\le n\le N \\ a_{\mathcal P}(n)=r,\ a_{\mathcal P}(n+h)=s}}1.
\end{equation}
We estimate the inner sum in \eqref{arith:small-grouping}.
Fix \(r,s\) for which this sum is nonzero, and choose an integer
\(n_0\) satisfying its summation conditions.
Since \((r,s)=1\), the conditions \(r\mid n\) and \(s\mid n+h\)
are equivalent to \(n=n_0+rs\ell\), with \(\ell\in\ZZ\).
The integers to be sieved and the sieving primes are therefore
\[
 \mathcal M=\{\ell\in\ZZ:1\le n_0+rs\ell\le N\},
 \qquad \mathcal P=\{p\le z:p\nmid h\}.
\]
The set \(\mathcal M\) lies in an interval of length at most
\(N/(rs)\). For \(\ell\in\mathcal M\) and \(n=n_0+rs\ell\),
\[
 \frac nr=\frac{n_0}r+s\ell,
 \qquad \frac{n+h}s=\frac{n_0+h}s+r\ell.
\]
For each \(p\in\mathcal P\), define
\[
 \Omega_p=\left\{u\in\ZZ/p\ZZ:
       \left(\frac{n_0}r+su\right)
       \left(\frac{n_0+h}s+ru\right)\equiv0\pmod p\right\}.
\]
Since all prime divisors of \(rs\) belong to \(\mathcal P\),
the displayed quotient identities give
\[
\begin{aligned}
 a_{\mathcal P}(n)=r,\quad a_{\mathcal P}(n+h)=s
 &\quad\Longleftrightarrow\quad
 p\nmid\frac nr\frac{n+h}s\quad(\forall p\in\mathcal P)\\
 &\quad\Longleftrightarrow\quad
 \ell\bmod p\notin\Omega_p\quad(\forall p\in\mathcal P).
\end{aligned}
\]
Thus \(\ell\mapsto n_0+rs\ell\), with inverse
\(n\mapsto(n-n_0)/(rs)\), is a bijection between the two
summation ranges in the sieve estimate below.

To determine \(|\Omega_p|\), note that
\[
 r\left(\frac{n_0}r+su\right)
 -s\left(\frac{n_0+h}s+ru\right)=-h\not\equiv0\pmod p.
\]
If \(p\mid rs\), coprimality of \(r,s\) shows that one linear
form has a single zero modulo \(p\), while the other is a nonzero
constant. If \(p\nmid rs\), both forms have a single zero, and
the identity shows that their zeros are distinct. Therefore
\begin{equation}\label{arith:sieve-residue-count}
 |\Omega_p|=\begin{cases}
 1,&p\mid rs,\\
 2,&p\nmid rs.
 \end{cases}
\end{equation}
If \(2\in\mathcal P\), the existence of \(n_0\) implies that
exactly one of \(r,s\) is even. Thus \(|\Omega_p|<p\) for every
\(p\in\mathcal P\).

Applying the large sieve in its sieving form
\cite[Theorem~7.14]{IwaniecKowalski} with these choices gives,
for every sieve parameter \(Q\ge1\),
\begin{equation}\label{arith:large-sieve-bound}
 \sum_{\substack{1\le n\le N\\
                 a_{\mathcal P}(n)=r,\ a_{\mathcal P}(n+h)=s}}1
 =\sum_{\substack{\ell\in\mathcal M\\
                  \ell\bmod p\notin\Omega_p\ (\forall p\in\mathcal P)}}1
 \ll\frac{N/(rs)+Q^2}{H(Q)},
\end{equation}
where
\[
 H(Q)=\sum_{\substack{d\le Q\\
                     p\mid d\Rightarrow p\in\mathcal P}}
       \mu^2(d)\prod_{p\mid d}\frac{|\Omega_p|}{p-|\Omega_p|},
\]
and \(\mu\) denotes the M\"obius function.

Take \(Q=z^{10}\), and write
\(H(\infty)=\prod_{p\in\mathcal P}(1-|\Omega_p|/p)^{-1}\)
for the unrestricted sum. For \(d>z^{10}\), we have
\(1\le\log d/(10\log z)\). Expanding
\(\log d=\sum_{p\mid d}\log p\) on the squarefree support and
interchanging the finite sums, write \(d=pm\), where
\(p\nmid m\). Thus
\[
\begin{aligned}
 H(\infty)-H(z^{10})
 &\le\frac1{10\log z}
       \sum_{\substack{d\ge1\\p\mid d\Rightarrow p\in\mathcal P}}
       \mu^2(d)(\log d)\prod_{p\mid d}\frac{|\Omega_p|}{p-|\Omega_p|}\\
 &=\frac1{10\log z}\sum_{p\in\mathcal P}
       \frac{|\Omega_p|\log p}{p-|\Omega_p|}
       \sum_{\substack{m\ge1,\ p\nmid m\\
                       q\mid m\Rightarrow q\in\mathcal P}}
       \mu^2(m)\prod_{q\mid m}\frac{|\Omega_q|}{q-|\Omega_q|}.
\end{aligned}
\]
Each prime \(q\in\mathcal P\setminus\{p\}\) occurs in the squarefree
integer \(m\) with exponent \(0\) or \(1\). The inner sum is therefore
an Euler product, giving
\[
\begin{aligned}
 H(\infty)-H(z^{10})
 &\le\frac1{10\log z}\sum_{p\in\mathcal P}
       \frac{|\Omega_p|\log p}{p-|\Omega_p|}
       \prod_{\substack{q\in\mathcal P\\q\ne p}}
       \left(1+\frac{|\Omega_q|}{q-|\Omega_q|}\right)\\
 &=\frac{H(\infty)}{10\log z}
       \sum_{p\in\mathcal P}\frac{|\Omega_p|\log p}{p}
 \le\left(\frac15+O\left(\frac1{\log z}\right)\right)H(\infty).
\end{aligned}
\]
The last inequality uses \(|\Omega_p|\le2\) and Mertens' estimate
\(\sum_{p\le z}(\log p)/p=\log z+O(1)\).
For sufficiently large \(t_\phi\), this gives
\begin{equation}\label{arith:sieve-denominator}
 H(z^{10})\ge\frac12H(\infty).
\end{equation}
The numerator in \eqref{arith:large-sieve-bound} is
\(\ll N/(rs)\) when \(Q=z^{10}\), since
\begin{equation}\label{arith:sieve-numerator}
 z^{20}=t_\phi^{1/(200\log\log t_\phi)}
 \le t_\phi^{49/100}\le\frac N{rs},
\end{equation}
by \(rs\le t_\phi^{1/100}\), \(N\ge t_\phi^{1-\varepsilon_0}\),
and \(\varepsilon_0\le1/2\). Combining
\eqref{arith:sieve-residue-count}, \eqref{arith:large-sieve-bound},
\eqref{arith:sieve-denominator}, and \eqref{arith:sieve-numerator},
with \(Q=z^{10}\), we obtain
\begin{equation}\label{arith:sifted-count}
 \sum_{\substack{1\le n\le N\\
                 a_{\mathcal P}(n)=r,\ a_{\mathcal P}(n+h)=s}}1
 \ll\frac N{rs}
       \prod_{p\in\mathcal P}\left(1-\frac{2-\boldsymbol1_{p\mid rs}}p\right).
\end{equation}
If the sum on the left of \eqref{arith:sifted-count} vanishes,
the bound is immediate.

Substituting \eqref{arith:sifted-count} into
\eqref{arith:small-grouping} and removing the restriction
\(rs\le t_\phi^{1/100}\), we obtain
\[
 M_f\ll N\sum_{\substack{r,s\ge1,\ (r,s)=1\\
                         p\mid rs\Rightarrow p\in\mathcal P}}
       \frac{|\lambda_\phi(r)\lambda_\phi(s)|^{k/(k-2)}}{rs}
       \prod_{p\in\mathcal P}\left(1-\frac{2-\boldsymbol1_{p\mid rs}}p\right)
 =N\prod_{p\in\mathcal P}\mathcal L_{p,k},
\]
where
\begin{equation}\label{arith:small-local}
 \mathcal L_{p,k}
 =1-\frac2p+
 2\left(1-\frac1p\right)
       \sum_{j\ge1}\frac{|\lambda_\phi(p^j)|^{k/(k-2)}}{p^j}.
\end{equation}
The term \(1-2/p\) comes from \(p\nmid rs\).
For each \(j\ge1\), the two cases
\((v_p(r),v_p(s))=(j,0)\) and \((0,j)\) give identical
contributions, accounting for the factor \(2\).
Since \(1-k\theta/(k-2)>25/32\), the bound
\eqref{arith:kim-sarnak} gives
\[
 \sum_{j\ge2}\frac{|\lambda_\phi(p^j)|^{k/(k-2)}}{p^j}
 \le\sum_{j\ge2}\frac{(j+1)^{k/(k-2)}}{p^{j(1-k\theta/(k-2))}}
 \ll_k p^{-2+2k\theta/(k-2)}.
\]
Substituting this into \eqref{arith:small-local} and using
\(1-1/p\le1\) and \(1+x\le e^x\), we obtain
\[
 \mathcal L_{p,k}\le
 \exp\left(\frac{2(|\lambda_\phi(p)|^{k/(k-2)}-1)}p
             +C_kp^{-2+2k\theta/(k-2)}\right).
\]
Since \(2-2k\theta/(k-2)>25/16>1\), the error is summable over primes.
Consequently, using \(|\lambda_\phi(p)|^{k/(k-2)}-1\ge-1\)
at the excluded primes \(p\mid h\),
\[
\begin{aligned}
 M_f&\ll_k N
 \exp\left(2\sum_{p\in\mathcal P}
                  \frac{|\lambda_\phi(p)|^{k/(k-2)}-1}{p}\right)\\
 &\ll_k N
 \exp\left(2\sum_{p\le z}
                  \frac{|\lambda_\phi(p)|^{k/(k-2)}-1}{p}
             +2\sum_{p\mid h}\frac1p\right).
\end{aligned}
\]
Finally, \(\exp(2\sum_{p\mid h}1/p)\ll_\tau h^\tau\):
for sufficiently large primes \(p\), \(2/p\le\tau\log p\), and
the remaining finite product is bounded in terms of \(\tau\).
This proves \eqref{arith:MU}.
\end{proof}

\subsection{Completion of the proof}
\nopagebreak

\begin{proof}[Proof of Proposition~\ref{prop:shifted}]
For \(1\le h\le N\), we have \(n,n+h\le2N\) on \(\mathcal G\).
Using \eqref{arith:UV}, H\"older's inequality with exponents
\(k/(k-2),k,k\), and the bounds \eqref{arith:MV} and
\eqref{arith:MU}, we obtain
\begin{equation}\label{arith:Holder}
\begin{aligned}
 &\sum_{n\in\mathcal G}|\lambda_\phi(n)\lambda_\phi(n+h)|
 \le M_f^{(k-2)/k}M_g^{2/k}\\
 &\qquad\ll_{k,\tau,\varepsilon_0}Nh^\tau
 \exp\left(\frac{2(k-2)}k
       \sum_{p\le z}\frac{|\lambda_\phi(p)|^{k/(k-2)}-1}{p}
       +C_{k,\varepsilon_0}R_k(t_\phi)\right).
\end{aligned}
\end{equation}

To estimate the prime sum in \eqref{arith:Holder}, we use the
tangent line inequality for \(x\mapsto x^{k/(2(k-2))}\) at
\(x=1-a\), as in \cite[remark following Lemma~3]{HS}. Since
\(0<k/(2(k-2))<1\), concavity and \eqref{eq:F-k} give, for \(x\ge0\),
\begin{equation}\label{arith:tangent}
 \frac{2(k-2)}k\left(x^{k/(2(k-2))}-1\right)
 \le(1-a)^{-(k-4)/(2(k-2))}(x-1+a)-a-\mathcal F_k(a).
\end{equation}
Since \(z\le t_\phi\), \eqref{eq:euler-short},
\eqref{arith:parameters}, and Mertens' estimate give
\begin{equation}\label{arith:prime-sums}
\begin{aligned}
 \sum_{p\le z}\frac{|\lambda_\phi(p)|^2}{p}
 &\le\log L(1,\Ad\phi)+\log\log t_\phi+O(1),\\
 \sum_{p\le z}\frac1p
 &=\log\log t_\phi-\log(4000\log\log t_\phi)+O(1).
\end{aligned}
\end{equation}
Apply \eqref{arith:tangent} with \(x=|\lambda_\phi(p)|^2\),
sum with weight \(1/p\), and use \eqref{arith:prime-sums}.
After subtracting \(\log L(1,\Ad\phi)\), we obtain
\begin{equation}\label{arith:normalization}
\begin{aligned}
 \frac{2(k-2)}k&
       \sum_{p\le z}\frac{|\lambda_\phi(p)|^{k/(k-2)}-1}{p}
       -\log L(1,\Ad\phi)\\
 &\qquad\le\bigl((1-a)^{-(k-4)/(2(k-2))}-1\bigr)
       \bigl(\log L(1,\Ad\phi)+a\log\log t_\phi\bigr)\\
 &\qquad\qquad{}-\mathcal F_k(a)\log\log t_\phi
       +O_{a,k}(\log\log\log t_\phi)\\
 &\qquad\le-\mathcal F_k(a)\log\log t_\phi
       +O_{a,k}(\log\log\log t_\phi).
\end{aligned}
\end{equation}
The last inequality uses \((1-a)^{-(k-4)/(2(k-2))}>1\) and the
hypothesis \(\log L(1,\Ad\phi)+a\log\log t_\phi\le0\).

Combining \eqref{arith:Holder}, \eqref{arith:normalization}, and
\eqref{arith:bad-bound}, we obtain
\begin{equation}\label{arith:pre-absorption}
\begin{aligned}
 \frac{S_h(N)}{N L(1,\Ad\phi)}
 &\ll_{a,k,\tau,\varepsilon_0}h^\tau
       (\log t_\phi)^{-\mathcal F_k(a)}
       \exp\left(C_{a,k,\varepsilon_0}
       \bigl(R_k(t_\phi)+\log\log\log t_\phi\bigr)\right)\\
 &\quad +(\log t_\phi)^{-8}.
\end{aligned}
\end{equation}
Since \(R_k(t_\phi)+\log\log\log t_\phi=o(\log\log t_\phi)\),
the exponential factor in \eqref{arith:pre-absorption} is at most
\((\log t_\phi)^\varepsilon\) for sufficiently large \(t_\phi\).
Also, \(\mathcal F_k(a)<3/2\) by \eqref{eq:F-k}, so the exceptional
term is smaller. Thus \eqref{arith:pre-absorption} proves
\eqref{arith:shifted-bound} for positive shifts.
For \(h<0\), the substitution \(m=n+h\) gives
\(S_h(N)\le S_{-h}(N)\), so the same bound applies.

Finally, \(\mathcal F_k(0)=\mathcal F_k'(0)=0\), so
\eqref{arith:F-lower} follows by twice integrating the bound
\[
 \mathcal F_k''(a)=\frac{k-4}{2(k-2)}
       (1-a)^{-(3k-8)/(2(k-2))}
       \ge\frac{k-4}{2(k-2)}.\qedhere
\]
\end{proof}

\begin{corollary}\label{arith:limiting-exponent}
Under the hypotheses of Proposition~\ref{prop:shifted}, the estimate
\eqref{arith:shifted-bound} holds with \(\mathcal F_k(a)\) replaced by
\begin{equation}\label{arith:F-eight}
 \mathcal F_8(a)=\frac32\bigl(1-(1-a)^{2/3}\bigr)-a
       =\frac{a^2}{6}+\frac{2a^3}{27}+O(a^4)
       \qquad(a\to0^+).
\end{equation}
The implied constant depends only on
\(a,\varepsilon,\tau,\varepsilon_0\).
\end{corollary}

\begin{proof}
By \eqref{eq:F-k}, \(\mathcal F_k(a)\to\mathcal F_8(a)\) as
\(k\to8^-\). Choose a fixed \(k\in(4,8)\), depending only on
\(a,\varepsilon\), such that
\(\mathcal F_8(a)-\mathcal F_k(a)<\varepsilon/2\).
Applying Proposition~\ref{prop:shifted} with \(\varepsilon/2\) in
place of \(\varepsilon\) gives the claimed estimate, since
\[
 -\mathcal F_k(a)+\frac\varepsilon2
 <-\mathcal F_8(a)+\varepsilon.
\]
The binomial expansion of \(\mathcal F_8(a)\), convergent for \(0<a<1\),
gives \eqref{arith:F-eight} and has positive coefficients from the
quadratic term onward.
\end{proof}


\section{Holowinsky's approach}
\label{geom:section}

Let \(\Gamma=\mathrm{PSL}_2(\ZZ)\), and let \(\Gamma_\infty\)
be the stabilizer of \(\infty\) in \(\Gamma\).
For \(h\in\ZZ\setminus\{0\}\) and
\(w\in C_c^\infty((0,\infty))\), define the Poincar\'e  series
\begin{equation}\label{geom:poincare-definition}
 P_{h,w}(z):=\sum_{\gamma\in\Gamma_\infty\backslash\Gamma}
 e(h\Re\gamma z)w(\Im\gamma z).
\end{equation}
Unfolding gives \(\mu(P_{h,w})=0\).
We prove the following consequence of a shifted sum estimate.

\begin{proposition}\label{prop:geometric}
Fix \(d>0\) and \(0<\epsilon_0\le1/4\). Suppose that, for every fixed
\(0<\tau<1\), an effective estimate
\begin{equation}\label{geom:shifted-input}
 S_h(N)\ll_{\tau,d,\epsilon_0}
 N L(1,\Ad\phi)(1+|h|)^\tau (\log t_\phi)^{-d}
 \qquad
 \bigl(t_\phi\le N\le t_\phi^{1+2\epsilon_0},\quad 0<|h|\le N\bigr)
\end{equation}
holds uniformly on a subfamily of the forms under consideration.
For every fixed
\(0<\tau<1\) and all sufficiently large \(t_\phi\),
\begin{equation}\label{geom:quantitative-recovery}
 \Big|\nu_{\phi}(\psi)-\frac3\pi\mu(\psi)\Big|
 \ll_{\tau,d,\epsilon_0}\|\psi\|_{C^3}
 \left(Y^{1/2+\tau}(\log t_\phi)^{-d}
       +\frac{(1+\log Y)^2}{\sqrt Y}\right)
\end{equation}
for every \(\psi\in C_c^\infty(\mathbb X)\) and every \(Y\ge1\)
satisfying \(1+Y\le t_\phi^{\epsilon_0}\).
The constants also depend on the implied constant and lower
bound on \(t_\phi\) in \eqref{geom:shifted-input}.
Consequently, for every fixed \(0<\eta<d/2\),
\begin{equation}\label{geom:final-recovery}
 \Big|\nu_{\phi}(\psi)-\frac3\pi\mu(\psi)\Big|
 \ll_{\eta,d,\epsilon_0}
 \|\psi\|_{C^3}(\log t_\phi)^{-\eta}.
\end{equation}
\end{proposition}

We first estimate the Poincar\'e periods and the Fourier coefficients
of the test function. An incomplete Eisenstein series then allows
us to combine these estimates by unfolding.

\subsection{Poincar\'e series and shifted convolution sums}

\begin{lemma}\label{geom:poincare-estimate}
Assume \eqref{geom:shifted-input}. Fix \(R_0>1\) and \(0<\tau<1\).
If \(y_0>0\), \(\supp w\subset[y_0,R_0y_0]\), and
\(1+y_0^{-1}\le t_\phi^{\epsilon_0}\), then
\begin{equation}\label{geom:poincare-bound}
 |\nu_{\phi}(P_{h,w})|
 \ll_{R_0,\tau,d,\epsilon_0}
 (1+y_0^{-1})(1+|h|)^\tau\|w\|_\infty  (\log t_\phi)^{-d}
\end{equation}
for every \(h\ne0\) and all sufficiently large \(t_\phi\).
\end{lemma}

\begin{proof}
Unfolding \eqref{geom:poincare-definition} and using
\eqref{geom:fourier-convention} and \eqref{geom:rho-normalization}, we obtain
\begin{equation}\label{geom:unfolded-poincare}
\begin{aligned}
 |\nu_\phi(P_{h,w})|
 &\le\frac{2\cosh(\pi t_\phi)\|w\|_\infty}{L(1,\Ad\phi)}
       \sum_{\substack{n\in\ZZ\\n\ne0,-h}}
       |\lambda_\phi(n)\lambda_\phi(n+h)|\\
 &\qquad\times\int_{y_0}^{R_0y_0}
       |K_{it_\phi}(2\pi|n|y)K_{it_\phi}(2\pi|n+h|y)|\,
       \frac{\mathrm{d}y}{y}.
\end{aligned}
\end{equation}
First suppose \(0<|h|\le t_\phi^{1/4}\), and put
\(N=C_0(1+y_0^{-1})t_\phi\), where \(C_0\) is a sufficiently large
absolute constant. For sufficiently large \(t_\phi\),
\[
 |h|\le t_\phi^{1/4}\le t_\phi\le N
 \le C_0t_\phi^{1+\epsilon_0}\le t_\phi^{1+2\epsilon_0},
\]
so \eqref{geom:shifted-input} applies to \(S_h(N)\) and \(S_{-h}(N)\).
In \eqref{geom:unfolded-poincare}, reindex the negative same-sign
pairs by their absolute frequencies. By \eqref{geom:bessel-dyadic},
the same-sign pairs with base frequency at most \(N\) contribute at most
\begin{equation}\label{geom:same-sign-bound}
\begin{aligned}
 &\frac{C_{R_0}\|w\|_\infty}{t_\phi L(1,\Ad\phi)}
       \bigl(S_h(N)+S_{-h}(N)\bigr)
 \ll_{R_0,\tau,d,\epsilon_0}
       (1+y_0^{-1})(1+|h|)^\tau\|w\|_\infty(\log t_\phi)^{-d}.
\end{aligned}
\end{equation}

A divisor bound and \eqref{arith:kim-sarnak} give
\(|\lambda_\phi(n)|\ll n^{1/4}\). For the remaining same-sign pairs,
we have \(n>N\) and \(m=n\pm h>0\), so \(m\asymp n\) and
\(n+m\ge3n/2\). Substituting \eqref{prelim:bessel-decay} into
\eqref{geom:unfolded-poincare}, we bound their total contribution
by a constant multiple of
\begin{equation}\label{geom:bessel-tail}
 \frac{\|w\|_\infty e^{\pi t_\phi}}{y_0L(1,\Ad\phi)}
 \sum_{n>N}n^{-1/2}e^{-3\pi n y_0}
 \ll\|w\|_\infty t_\phi^{2\epsilon_0}(\log t_\phi)e^{-ct_\phi}.
\end{equation}
Here we used \(N y_0=C_0(1+y_0)t_\phi\) to sum the geometric series,
enlarged \(C_0\), and applied \(y_0^{-1}\le t_\phi^{\epsilon_0}\)
and \eqref{eq:euler-real-zf}.

There are at most \(|h|\) opposite-sign pairs, with both absolute
frequencies at most \(|h|\). The same coefficient bound gives a
coefficient sum \(O((1+|h|)^2)\), so \eqref{geom:bessel-dyadic}
and \eqref{eq:euler-real-zf} bound their contribution by
\begin{equation}\label{geom:opposite-sign-bound}
 C_{R_0}\|w\|_\infty\frac{(1+|h|)^2\log t_\phi}{t_\phi}
 \ll_{R_0}\|w\|_\infty t_\phi^{-1/2}\log t_\phi.
\end{equation}
Combining \eqref{geom:unfolded-poincare} with
\eqref{geom:same-sign-bound}--\eqref{geom:opposite-sign-bound}
proves \eqref{geom:poincare-bound} for \(0<|h|\le t_\phi^{1/4}\).

For the remaining shifts, use the elementary bound
\begin{equation}\label{geom:poincare-sup}
 \|P_{h,w}\|_\infty\ll(1+y_0^{-1})\|w\|_\infty.
\end{equation}
For \(z=x+iy\) in the standard fundamental domain, a contributing
bottom row with \(c>0\) satisfies
\[
 1\le c\le(y_0y)^{-1/2},\qquad |cx+d|\le\sqrt{y/y_0}.
\]
The number of such pairs is
\[
 \ll(y_0y)^{-1/2}(1+\sqrt{y/y_0})\ll1+y_0^{-1}.
\]
Including the translation coset proves \eqref{geom:poincare-sup}.
Since \(\nu_{\phi}\) is a probability measure, \eqref{geom:poincare-sup}
implies \eqref{geom:poincare-bound} for \(|h|>t_\phi^{1/4}\) whenever
\(t_\phi^{\tau/4}\ge(\log t_\phi)^d\). This holds for all sufficiently
large \(t_\phi\), with a lower bound depending only on \(\tau,d\).
\end{proof}

\subsection{Fourier coefficients of the test function}

For \(\psi\in C_c^\infty(\mathbb X)\), write
\[
 \widehat\psi(h,y)=\int_0^1\psi(x+iy)e(-hx)\,\mathrm{d}x
 \qquad(h\in\ZZ,\ y>0).
\]
\begin{lemma}\label{lem:horizontal-fourier}
For every \(y>0\),
\begin{equation}\label{geom:test-constant-term}
 \widehat\psi(0,y)=\frac3\pi\mu(\psi)
       +O\bigl(\|\psi\|_{C^3}\sqrt y\bigr).
\end{equation}
For every fixed \(0<\tau<1\) and \(Y\ge1\),
\begin{equation}\label{geom:test-fourier-sum}
 \sum_{h\ne0}(1+|h|)^\tau
       \sup_{1/Y\le y\le2/Y}|\widehat\psi(h,y)|
 \ll_\tau \|\psi\|_{C^3}Y^{1/2+\tau}.
\end{equation}
\end{lemma}

\begin{proof}
Since \(\psi\in C_c^\infty(\mathbb X)\), its spectral expansion converges
locally uniformly, so we may take horizontal constant terms.
The cuspidal terms vanish, and the constant term of
\(E(z,1/2+it)\) has absolute value at most \(2\sqrt y\);
see \cite[Chapter~15]{IwaniecKowalski}.
Thus \eqref{anal:weighted-spectral-sum} gives
\[
 \left|\widehat\psi(0,y)-\frac3\pi\mu(\psi)\right|
 \le\frac{\sqrt y}{2\pi}
       \int_\RR|\langle\psi,E(\cdot,1/2+it)\rangle|\,\mathrm{d}t
 \ll\|\psi\|_{C^3}\sqrt y,
\]
which proves \eqref{geom:test-constant-term}.

For \(z=x+iy\in\HH\), choose \(\gamma\in\Gamma\) with
\(\gamma z\in\mathcal F\). The bounds
\[
 |\gamma^{(m)}(z)|\le m!\frac{\Im\gamma z}{y^m}
 \qquad(1\le m\le3)
\]
and the chain rule show that
\begin{equation}\label{geom:global-derivatives}
 y^{r+s}|\partial_x^r\partial_y^s\psi(z)|
 \ll\|\psi\|_{C^3}
 \qquad(z\in\HH,\ r+s\le3).
\end{equation}
For \(1/Y\le y\le2/Y\) and \(s=0,1\), apply Cauchy--Schwarz
with weights \((1+(h/Y)^2)^2\), followed by Parseval in \(x\).
Since
\(\sum_{h\ne0}(1+|h|)^{2\tau}(1+(h/Y)^2)^{-2}
\ll_\tau Y^{1+2\tau}\), \eqref{geom:global-derivatives} gives
\begin{equation}\label{geom:fixed-height-fourier}
\begin{aligned}
 \sum_{h\ne0}(1+|h|)^\tau
             |\partial_y^s\widehat\psi(h,y)|
 &\ll_\tau Y^{1/2+\tau}
   \left(\sum_{r=0}^2Y^{-2r}\int_0^1
          |\partial_x^r\partial_y^s\psi(x+iy)|^2\,\mathrm dx\right)^{1/2}\\
 &\ll_\tau\|\psi\|_{C^3}Y^{s+1/2+\tau}.
\end{aligned}
\end{equation}
The fundamental theorem of calculus and
\eqref{geom:fixed-height-fourier} give
\begin{align*}
 &\sum_{h\ne0}(1+|h|)^\tau
       \sup_{1/Y\le y\le2/Y}|\widehat\psi(h,y)|\\
 &\quad\le\sum_{h\ne0}(1+|h|)^\tau|\widehat\psi(h,1/Y)|
       +\int_{1/Y}^{2/Y}\sum_{h\ne0}(1+|h|)^\tau
                   |\partial_y\widehat\psi(h,y)|\,\mathrm dy\\
 &\quad\ll_\tau\|\psi\|_{C^3}Y^{1/2+\tau},
\end{align*}
which proves \eqref{geom:test-fourier-sum}.
\end{proof}

\subsection{Unfolding an incomplete Eisenstein series}

\begin{proof}[Proof of Proposition~\ref{prop:geometric}]
Fix a nonnegative \(w\in C_c^\infty((1,2))\), normalized by
\[
 \frac3\pi\int_0^\infty w(y)\,\frac{\mathrm{d}y}{y^2}=1,
\]
and define the incomplete Eisenstein series
\begin{equation}\label{geom:incomplete-eisenstein}
 E_Y(z)=\sum_{\gamma\in\Gamma_\infty\backslash\Gamma}
                 w(Y\Im\gamma z).
\end{equation}
Mellin inversion and shifting the contour to \(\Re s=1/2\), as in
\cite[Appendix~A.2]{HoloShift}, give
\begin{equation}\label{geom:eisenstein-approximation}
 E_Y(z)=Y+O\bigl(\sqrt{Yy}\bigr)
 \qquad(z=x+iy\in\mathcal F).
\end{equation}
Here the main term comes from the pole of \(E(z,s)\) at \(s=1\).
The bound \(E(z,1/2+it)\ll(1+|t|)^3\sqrt y\) on \(\mathcal F\)
and the rapid decay of the Mellin transform of the fixed function
\(w\) give the error term.
The coset count used in \eqref{geom:poincare-sup} also gives
\(0\le E_Y\ll Y\).

We first estimate the error in replacing \(E_Y\) by \(Y\).
On \(\mathcal F\), the series
\(E_Y\) vanishes when \(y>2Y\): the translation coset has \(Yy>2\),
and every nontranslation coset satisfies
\(\Im\gamma z\le1/y<1/Y\).
Soundararajan's cusp bound \cite[Proposition~2 and its proof]{SoundQUE}
gives
\begin{equation}\label{geom:cusp-tail}
 \nu_\phi(\{y>R\})\ll\frac{1+\log R}{\sqrt R}
 \qquad(R\ge1),
\end{equation}
where heights are taken in \(\mathcal F\). Partial integration yields
\begin{equation}\label{geom:truncated-height}
\begin{aligned}
 \int_{\{y\le2Y\}}\sqrt y\,\mathrm{d}\nu_\phi
 &\ll1+\int_1^{2Y}\frac{\nu_\phi(\{y>R\})}{\sqrt R}\,\mathrm{d}R\\
 &\ll1+\int_1^{2Y}\frac{1+\log R}{R}\,\mathrm{d}R
 \ll(1+\log Y)^2.
\end{aligned}
\end{equation}
Combining \eqref{geom:eisenstein-approximation},
\eqref{geom:cusp-tail}, and \eqref{geom:truncated-height}, we obtain
\begin{equation}\label{geom:eisenstein-mass}
\begin{aligned}
 \int_{\mathbb X}|E_Y-Y|\,\mathrm{d}\nu_\phi
 &\ll\sqrt Y\int_{\{y\le2Y\}}\sqrt y\,\mathrm{d}\nu_\phi
                +Y\nu_\phi(\{y>2Y\})\\
 &\ll\sqrt Y(1+\log Y)^2.
\end{aligned}
\end{equation}

In particular, \eqref{geom:eisenstein-mass} gives
\(\nu_\phi(E_Y)=Y+O(\sqrt Y(1+\log Y)^2)\) and
\begin{equation}\label{geom:inserted-test}
 \nu_\phi(E_Y\psi)=Y\nu_\phi(\psi)
           +O\bigl(\|\psi\|_{C^3}\sqrt Y(1+\log Y)^2\bigr).
\end{equation}
Unfolding \eqref{geom:incomplete-eisenstein} gives
\begin{equation}\label{geom:unfolded-test}
 \nu_\phi(E_Y\psi)
 =\int_0^\infty w(Yy)\int_0^1
      \psi(x+iy)|\phi(x+iy)|^2\,\mathrm{d}x\,\frac{\mathrm{d}y}{y^2}.
\end{equation}
Expand \(\psi\) in its horizontal Fourier series. By
\eqref{geom:test-constant-term}, its constant term contributes
\[
 \frac3\pi\mu(\psi)\nu_\phi(E_Y)
 +O\bigl(\|\psi\|_{C^3}Y^{-1/2}\nu_\phi(E_Y)\bigr)
 =\frac3\pi\mu(\psi)\nu_\phi(E_Y)
 +O\bigl(\|\psi\|_{C^3}\sqrt Y\bigr),
\]
since \(\nu_\phi(E_Y)\ll Y\).
For \(h\ne0\), put \(w_h(y)=w(Yy)\widehat\psi(h,y)\).
Equations \eqref{geom:inserted-test} and \eqref{geom:unfolded-test}
therefore give
\begin{equation}\label{geom:recovery-identity}
 Y\nu_\phi(\psi)=\frac3\pi\mu(\psi)\nu_\phi(E_Y)
 +\sum_{h\ne0}\nu_\phi(P_{h,w_h})
 +O\bigl(\|\psi\|_{C^3}\sqrt Y(1+\log Y)^2\bigr).
\end{equation}
The bound \eqref{geom:poincare-sup} and
\eqref{geom:test-fourier-sum} imply
\(\sum_{h\ne0}\|P_{h,w_h}\|_\infty<\infty\), which justifies
periodization and integration of the Fourier series.

Apply Lemma~\ref{geom:poincare-estimate} with \(y_0=1/Y\) and
\(R_0=2\). Its height condition is exactly
\(1+Y\le t_\phi^{\epsilon_0}\). By \eqref{geom:test-fourier-sum},
\begin{equation}\label{geom:nonzero-period-sum}
\begin{aligned}
 \sum_{h\ne0}|\nu_\phi(P_{h,w_h})|
 &\ll_{\tau,d,\epsilon_0}Y(\log t_\phi)^{-d}
            \sum_{h\ne0}(1+|h|)^\tau\|w_h\|_\infty\\
 &\ll_{\tau,d,\epsilon_0}
       \|\psi\|_{C^3}Y^{3/2+\tau}(\log t_\phi)^{-d}.
\end{aligned}
\end{equation}
Substituting \eqref{geom:eisenstein-mass} and
\eqref{geom:nonzero-period-sum} into \eqref{geom:recovery-identity},
using \((3/\pi)|\mu(\psi)|\le\|\psi\|_\infty\), and dividing by
\(Y\), proves \eqref{geom:quantitative-recovery}.

For \(0<\eta<d/2\), choose \(0<\tau<1\) so that
\(\eta<d/(2(1+\tau))\), and take
\[
 Y=(\log t_\phi)^{d/(1+\tau)}.
\]
For sufficiently large \(t_\phi\), the condition
\(1+Y\le t_\phi^{\epsilon_0}\) holds, and
\eqref{geom:quantitative-recovery} gives
\[
 \left|\nu_\phi(\psi)-\frac3\pi\mu(\psi)\right|
 \ll_{\tau,d,\epsilon_0}\|\psi\|_{C^3}
 (1+\log\log t_\phi)^2
 (\log t_\phi)^{-d/(2(1+\tau))}.
\]
Absorbing \((1+\log\log t_\phi)^2\) proves
\eqref{geom:final-recovery}.
\end{proof}

The next lemma retains the exponent \(d\) from
\eqref{geom:shifted-input} for the nonzero modes and bounds the
zero mode using \eqref{anal:continuous-period}.

\begin{lemma}\label{lem:direct-partition}
Assume \eqref{geom:shifted-input} with \(\tau=1/2\).
Then, uniformly for \(\psi\in C_c^\infty(\mathbb X)\),
\begin{equation}\label{dp:recovery}
 \left|\nu_\phi(\psi)-\frac3\pi\mu(\psi)\right|
 \ll_{d,\delta_3,\epsilon_0}\|\psi\|_{C^3}
 \left((\log t_\phi)^{-d}
       +\frac{(\log t_\phi)^{-\delta_3}}{L(1,\Ad\phi)}
       +t_\phi^{-1/4}\right).
\end{equation}
The constants also depend on the constants in
\eqref{geom:shifted-input} and \eqref{eq:WS3}.
\end{lemma}

\begin{proof}
Fix a smooth function \(0\le\chi\le1\) such that
\(\chi(y)=0\) for \(y\le1/4\) and \(\chi(y)=1\) for \(y\ge1/2\), and put
\[
 E_\chi(z)=\sum_{\gamma\in\Gamma_\infty\backslash\Gamma}
                   \chi(\Im\gamma z),
 \qquad
 \Psi(x+iy)=\frac{\chi(y)\psi(x+iy)}{E_\chi(x+iy)}.
\]
The sum is locally finite. On \(\mathcal F\), the translation coset
contributes one, and the coset count in \eqref{geom:poincare-sup},
with lower height \(1/4\), gives \(1\le E_\chi\ll1\).
All derivatives of \(\chi\) are supported in \([1/4,1/2]\).
The same count and the chain rule used in
\eqref{geom:global-derivatives} therefore bound the weighted derivatives
of \(E_\chi\) and \(E_\chi^{-1}\) through order three absolutely on
\(\mathcal F\); invariance extends these bounds to \(\HH\).
Consequently,
\begin{equation}\label{dp:partition}
 \sum_{\gamma\in\Gamma_\infty\backslash\Gamma}\Psi(\gamma z)=\psi(z),
 \qquad
 y^{r+s}|\partial_x^r\partial_y^s\Psi(x+iy)|
 \ll\|\psi\|_{C^3}\quad(r+s\le3).
\end{equation}
The function \(\Psi\) is periodic in \(x\), with compact support in the
\(y\)-variable contained in \([1/4,\infty)\). Write
\(\widehat\Psi(h,y)=\int_0^1\Psi(x+iy)e(-hx)\,\mathrm dx\).
Two integrations by parts in \(x\) give
\(|\widehat\Psi(h,y)|\ll|h|^{-2}y^{-2}\|\psi\|_{C^3}\) for \(h\ne0\).

Choose a fixed smooth dyadic partition of unity \(\{\chi_j\}_{j\in\ZZ}\),
with \(\supp\chi_j\subset[2^{j-1},2^{j+1}]\) and uniformly bounded terms.
Only \(j\ge-3\) can contribute. Extend
\eqref{geom:poincare-definition} to \(h=0\), and put
\(w(y)=\widehat\Psi(0,y)\). Expanding \eqref{dp:partition} gives
\begin{equation}\label{dp:decomposition}
 \psi=P_{0,w}+\sum_{j\ge-3}\sum_{h\ne0}
                  P_{h,\chi_j\widehat\Psi(h,\cdot)}.
\end{equation}
For the piece indexed by \(j\), take \(y_0=2^{j-1}\) and \(R_0=4\).
Since \(j\ge-3\) gives \(1+y_0^{-1}\le17\),
Lemma~\ref{geom:poincare-estimate} applies with \(\tau=1/2\)
once \(t_\phi^{\epsilon_0}\ge17\). Hence
\begin{equation}\label{dp:nonzero}
\begin{aligned}
 \sum_{j\ge-3}\sum_{h\ne0}|\nu_\phi(P_{h,\chi_j\widehat\Psi(h,\cdot)})|
 &\ll\|\psi\|_{C^3}(\log t_\phi)^{-d}
       \sum_{j\ge-3}(1+2^{1-j})2^{-2j}
       \sum_{h\ne0}|h|^{-3/2}\\
 &\ll\|\psi\|_{C^3}(\log t_\phi)^{-d}.
\end{aligned}
\end{equation}
Using \eqref{geom:poincare-sup} in the same calculation proves absolute
uniform convergence in \eqref{dp:decomposition}.

For the zero mode, the same coset count and chain rule give
\begin{equation}\label{dp:zero-norm}
 \|P_{0,w}\|_{C^3}
 \ll\sum_{r=0}^3\sup_{y>0}y^r|w^{(r)}(y)|
 \ll\|\psi\|_{C^3}.
\end{equation}
Also \(P_{0,w}\in C_c^\infty(\mathbb X)\): on \(\mathcal F\), all
nontranslation terms vanish for \(y>4\), and \(w(y)=0\) for sufficiently
large \(y\). Unfolding and \eqref{dp:partition} give
\(\mu(P_{0,w})=\mu(\psi)\) and
\(\langle P_{0,w},\phi_j\rangle=0\).
Apply Lemma~\ref{lem:spectral-coefficients} to \(P_{0,w}\).
Its spectral expansion has only the constant and continuous parts, so
\eqref{anal:continuous-period}, \eqref{anal:high-spectrum}, and
\eqref{dp:zero-norm} give
\begin{equation}\label{dp:zero-bound}
 \left|\nu_\phi(P_{0,w})-\frac3\pi\mu(\psi)\right|
 \ll_{\delta_3}\|\psi\|_{C^3}
 \left(\frac{(\log t_\phi)^{-\delta_3}}{L(1,\Ad\phi)}
       +t_\phi^{-1/4}\right).
\end{equation}
Combining \eqref{dp:decomposition}, \eqref{dp:nonzero}, and
\eqref{dp:zero-bound} proves \eqref{dp:recovery}.
\end{proof}


\section{Proofs of the main results}\label{sec:assembly}

The proof of Theorem~\ref{thm:main} combines Proposition~\ref{prop:large-A} with Proposition~\ref{prop:geometric} and Lemma~\ref{lem:direct-partition}. The two corollaries follow by smooth
approximation.

\begin{proof}[Proof of Theorem~\ref{thm:main}]
Fix \(\psi\in C_c^\infty(\mathbb X)\). Let \(\delta_3,\delta_6>0\)
satisfy \eqref{eq:WS6}--\eqref{eq:WS3} with the uniformity stated in
Section~\ref{sec:weak-subconvexity}. Choose \(0<a<b<1\) and \(\eta>0\)
such that
\begin{equation}\label{eq:saving-conditions}
 \eta<\min\left\{\frac{\delta_6}{2}-a,\ \delta_3-b,
              \mathcal F_8(a),\ \frac{\mathcal F_8(b)}2\right\}.
\end{equation}
We first prove \eqref{eq:QUE-delta}, treating three ranges of
\(L(1,\Ad\phi)\).

If \(L(1,\Ad\phi)\ge(\log t_\phi)^{-a}\), then
Proposition~\ref{prop:large-A} and \eqref{eq:saving-conditions} give
\begin{equation}\label{eq:large-adjoint-case}
\begin{aligned}
 \left|\nu_\phi(\psi)-\frac3\pi\mu(\psi)\right|
 &\ll_{\delta_3,\delta_6}\|\psi\|_{C^3}
    \left((\log t_\phi)^{-\delta_6/2+a}
         +(\log t_\phi)^{-\delta_3+a}+t_\phi^{-1/4}\right)\\
 &\ll_{\delta_3,\delta_6,\eta}\|\psi\|_{C^3}(\log t_\phi)^{-\eta}.
\end{aligned}
\end{equation}
Here \(\delta_3-a>\delta_3-b>\eta\).

Next, suppose that
\((\log t_\phi)^{-b}\le L(1,\Ad\phi)\le(\log t_\phi)^{-a}\).
Take
\[
 d=\frac{\mathcal F_8(a)+\eta}{2},\qquad \eta<d<\mathcal F_8(a).
\]
Corollary~\ref{arith:limiting-exponent}, with
\(\varepsilon=\mathcal F_8(a)-d\) and \(\varepsilon_0=1/500\),
gives \eqref{geom:shifted-input} with \(\epsilon_0=1/1000\).
Since \(\delta_3-b>\eta\) by \eqref{eq:saving-conditions},
Lemma~\ref{lem:direct-partition} gives
\begin{equation}\label{eq:middle-adjoint-case}
\begin{aligned}
 \left|\nu_\phi(\psi)-\frac3\pi\mu(\psi)\right|
 &\ll_{a,d,\delta_3}\|\psi\|_{C^3}
   \left((\log t_\phi)^{-d}+(\log t_\phi)^{-\delta_3+b}
                         +t_\phi^{-1/4}\right)\\
 &\ll_{a,\delta_3,\eta}\|\psi\|_{C^3}(\log t_\phi)^{-\eta}.
\end{aligned}
\end{equation}

Finally, suppose that \(L(1,\Ad\phi)\le(\log t_\phi)^{-b}\).
Choose
\(d=(\mathcal F_8(b)+2\eta)/2\), so that
\(2\eta<d<\mathcal F_8(b)\) by \eqref{eq:saving-conditions}.
Corollary~\ref{arith:limiting-exponent}, now with
\(\varepsilon=\mathcal F_8(b)-d\) and \(\varepsilon_0=1/500\),
supplies \eqref{geom:shifted-input} with \(\epsilon_0=1/1000\).
Proposition~\ref{prop:geometric} applies since \(\eta<d/2\).
Combining \eqref{geom:final-recovery} with
\eqref{eq:large-adjoint-case} and \eqref{eq:middle-adjoint-case} gives
\begin{equation}\label{eq:QUE-delta}
 \left|\nu_\phi(\psi)-\frac3\pi\mu(\psi)\right|
 \ll_{\delta_3,\delta_6,a,b,\eta}\|\psi\|_{C^3}(\log t_\phi)^{-\eta}.
\end{equation}

To verify \eqref{eq:saving-conditions} for \(0<\delta_6,\delta_3\le1\),
take \(\eta\) as in \eqref{eq:input-saving}. The binomial expansion gives
\begin{equation}\label{eq:discrete-parameter-saving}
 \eta\le\frac{\delta_6^2}{24}\left(1+\frac{\delta_6}{18}\right)
 <\frac{\delta_6}{2}-1+\left(1-\frac{\delta_6}{3}\right)^{3/2}.
\end{equation}
Hence \(\mathcal F_8(\delta_6/2-\eta)>\eta\) by \eqref{arith:F-eight}.
Take \(b=\sqrt{12\eta}\le\sqrt3\delta_3/2<1\).
The positive Taylor coefficients in \eqref{arith:F-eight} give
\begin{equation}\label{eq:continuous-parameter-saving}
 \frac{\mathcal F_8(b)}2>\frac{b^2}{12}=\eta,\qquad
 \delta_3-b\ge\left(1-\frac{\sqrt3}{2}\right)\delta_3
 >\frac{\delta_3^2}{16}\ge\eta.
\end{equation}
Since \(\mathcal F_8\) is continuous and increasing,
\eqref{eq:discrete-parameter-saving} and
\eqref{eq:continuous-parameter-saving} allow a choice
\(0<a<\min\{b,\delta_6/2-\eta\}\) with \(\mathcal F_8(a)>\eta\).
This verifies \eqref{eq:saving-conditions} for the saving
\eqref{eq:input-saving}.

For these choices, \eqref{eq:QUE-delta} holds for \(t_\phi\ge t_0\),
where \(t_0>3\) is effectively computable and independent of \(\psi\).
Since \(\nu_\phi\) and \((3/\pi)\mu\) are probability measures,
for \(3<t_\phi<t_0\) we have
\[
 \left|\nu_\phi(\psi)-\frac3\pi\mu(\psi)\right|
 \le2\|\psi\|_\infty
 \le2(\log t_0)^\eta\|\psi\|_{C^3}(\log t_\phi)^{-\eta}.
\]
Thus \eqref{eq:QUE-delta} holds for all \(\phi\) after enlarging
the implied constant. Take \(\delta_6=29/42\) and
\(\delta_3=2/3\) from \eqref{eq:weak-delta}. Then
\[
 \frac{\delta_6^2}{24}\left(1+\frac{\delta_6}{18}\right)
 >\frac1{51}\cdot\frac{51}{50}=\frac1{50},\qquad
 \frac{\delta_3^2}{16}=\frac1{36}>\frac1{50}.
\]
Therefore \eqref{eq:input-saving} gives \(\eta>1/50\), and
\eqref{eq:QUE-delta} proves \eqref{eq:main-QUE}.
\end{proof}

\begin{proof}[Proof of Corollary~\ref{cor:domains}]
For sufficiently small \(h>0\), mollifying the indicators of inner
and outer neighborhoods of \(\Omega\) in fixed local coordinate lifts
(cf.\ \cite[p.~1601]{LMR}) gives
\(\psi_h^\pm\in C_c^\infty(\mathbb X)\) such that
\(0\le\psi_h^-\le\mathbf1_\Omega\le\psi_h^+\le1\) and
\begin{equation}\label{eq:domain-cutoffs}
 \|\psi_h^\pm\|_{C^3}\ll_\Omega h^{-3},
 \qquad \mu(\psi_h^+-\psi_h^-)\ll_\Omega h.
\end{equation}
Here one averages over finite stabilizers when necessary; the second
bound follows because the boundary strip has area \(O_\Omega(h)\).
The pointwise bounds, \eqref{eq:main-QUE}, and
\eqref{eq:domain-cutoffs} give
\begin{equation}\label{eq:domain-smoothed}
 \left|\int_\Omega|\phi(z)|^2\,\mathrm{d}\mu(z)-\frac3\pi\mu(\Omega)\right|
 \ll_\Omega h+h^{-3}(\log t_\phi)^{-1/50}.
\end{equation}
Taking \(h=(\log t_\phi)^{-1/200}\) proves \eqref{eq:domain-QUE}
for sufficiently large \(t_\phi\); enlarging the implied constant
covers the remaining range, since \(\|\phi\|_2=1\).
\end{proof}

\begin{proof}[Proof of Corollary~\ref{cor:shrinking-balls}]
Let \(z\in\mathcal K\), take \(r>0\) sufficiently small in terms
of \(\mathcal K\), and let \(0<h<r/2\).
The preceding smoothing construction in finitely many fixed local
coordinate lifts gives \(\psi_h^\pm\in C_c^\infty(\mathbb X)\) with
\begin{equation}\label{eq:ball-cutoffs}
 \begin{gathered}
 \mathbf1_{B(z,r-h)}\le\psi_h^-\le\mathbf1_{B(z,r)}
 \le\psi_h^+\le\mathbf1_{B(z,r+h)},\qquad 
 \|\psi_h^\pm\|_{C^3}\ll_{\mathcal K}h^{-3}.
 \end{gathered}
\end{equation}
Choose a lift \(\widetilde z\) in a fixed compact subset of \(\HH\).
The annulus \(B(z,r+h)\setminus B(z,r-h)\) is contained in the
projection of the corresponding hyperbolic annulus centered at
\(\widetilde z\). Hence \eqref{eq:ball-cutoffs} gives
\begin{equation}\label{eq:ball-boundary}
 \begin{aligned}
 \mu(\psi_h^+-\psi_h^-)
 &\le\mu\bigl(B(z,r+h)\setminus B(z,r-h)\bigr)
 \le4\pi\sinh r\sinh h\ll rh.
 \end{aligned}
\end{equation}
The projection has bounded multiplicity on compact sets, so
\(\mu(B(z,r))\asymp_{\mathcal K}r^2\).
Combining \eqref{eq:main-QUE}, \eqref{eq:ball-cutoffs}, and
\eqref{eq:ball-boundary}, and dividing by the ball area, gives
\begin{equation}\label{eq:ball-smoothed}
 \left|\frac{1}{\mu(B(z,r))}
 \int_{B(z,r)}|\phi(w)|^2\,\mathrm{d}\mu(w)-\frac3\pi\right|
 \ll_{\mathcal K}\frac hr+\frac{(\log t_\phi)^{-1/50}}{r^2h^3}.
\end{equation}
Balancing the two terms in \eqref{eq:ball-smoothed} gives
\[
 \frac hr=\frac{(\log t_\phi)^{-1/50}}{r^2h^3}
 \quad\Longleftrightarrow\quad
 h=r^{-1/4}(\log t_\phi)^{-1/200}.
\]
For \(r=(\log t_\phi)^{-\beta}\) and \(0<\beta<1/250\),
\[
 \frac hr=r^{-5/4}(\log t_\phi)^{-1/200}
 =(\log t_\phi)^{-(1-250\beta)/200}\longrightarrow0.
\]
Since \(r\to0\) as well, this choice satisfies the restrictions on
\(r\) and \(h\) for sufficiently large \(t_\phi\), depending only on
\(\mathcal K\) and \(\beta\).
Substituting into \eqref{eq:ball-smoothed} proves
\eqref{eq:shrinking-ball-QUE} uniformly for \(z\in\mathcal K\).
\end{proof}


\appendix
\section{Uniform weak subconvexity bounds}
\label{sec:uniform-weak-subconvexity}

We prove Lemma~\ref{lem:weak-subconvexity} with the exponents in
\eqref{eq:weak-delta} by Fourier analysis.
These exponents suffice for our application, and we do not pursue
further optimization.

\subsection{Estimates for the coefficients}
\label{app:coefficient-estimates}

\begin{lemma}\label{app:local-second-moment}
Uniformly for \(\xi\ge\max\{2,\tfrac32\log t_\phi\}\), we have
\begin{equation}\label{app:local-prime-second}
 \sum_{e^\xi\le p\le e^{\xi+1}}
 \frac{|\lambda_\phi(p)|^2\log p}{p}\ll1.
\end{equation}
\end{lemma}

\begin{proof}
We first estimate the logarithm and logarithmic derivative of
\(L(s,\phi\times\phi)\).
Let \(\sigma=1+1/\xi\). With \(a_\phi(n)\) as in
\eqref{prelim:log-derivative-coefficients}, \eqref{eq:euler-rs-positive} reads
\begin{equation}\label{app:local-rs-logderivative}
 -\frac{L'}{L}(s,\phi\times\phi)
 =\sum_{n\ge2}\frac{\Lambda(n)a_\phi(n)^2}{n^s}
 \qquad(\Re s>1).
\end{equation}
The coefficients \(\Lambda(n)a_\phi(n)^2\) are nonnegative.
Cauchy--Schwarz, Chebyshev's estimate, and
\eqref{arith:eighth-prime-power-moment} give
\begin{equation}\label{app:local-logarithm}
 \begin{aligned}
 |\log L(\sigma+iv,\phi\times\phi)|^2
 &\le\left(\sum_{n\ge2}\frac{\Lambda(n)|a_\phi(n)|^4}{n^\sigma}\right)
       \left(\sum_{n\ge2}\frac{\Lambda(n)}{n^\sigma(\log n)^2}\right)
 \ll\xi.
 \end{aligned}
\end{equation}

We next prove the mean square bound
\begin{equation}\label{app:local-logderivative-norm}
 \int_\RR e^{-2v^2}
 \left|\frac{L'}{L}(\sigma+iv,\phi\times\phi)\right|^2\,\mathrm dv
 \ll\xi.
\end{equation}
The Gaussian identity
\begin{equation}\label{app:gaussian-transform}
 \int_\RR e^{-2v^2+ivx}\,\mathrm dv
 =\sqrt{\pi/2}\,e^{-x^2/8}
\end{equation}
gives, after expanding the square,
\begin{equation}\label{app:local-logderivative-expansion}
 \begin{aligned}
 &\int_\RR e^{-2v^2}
       \left|\frac{L'}{L}(\sigma+iv,\phi\times\phi)\right|^2\,\mathrm dv\\
 &\quad=\sqrt{\pi/2}\sum_{m,n\ge2}
       \frac{\Lambda(m)\Lambda(n)a_\phi(m)^2a_\phi(n)^2}{(mn)^\sigma}
       \exp\!\left(-\frac{(\log(m/n))^2}{8}\right).
 \end{aligned}
\end{equation}
For \(e^\ell\le m<e^{\ell+1}\) and \(e^k\le n<e^{k+1}\), with
\(\ell,k\in\ZZ_{\ge0}\), we have
\begin{equation}\label{app:local-gaussian-blocks}
 \exp\!\left(-\frac{(\log(m/n))^2}{8}\right)
 \ll e^{-(\ell-k)^2/16},\qquad
 \sum_{k\ge0}e^{-(\ell-k)^2/16}\ll1.
\end{equation}
Group the double sum in \eqref{app:local-logderivative-expansion}
into these intervals. Cauchy--Schwarz in \(\ell,k\), together with
\eqref{app:local-gaussian-blocks}, bounds it by the sum of squares below.
On each interval, Cauchy--Schwarz and Chebyshev's estimate give
\begin{multline}\label{app:local-block-cauchy}
 \sum_{\ell\ge0}
       \left(\sum_{e^\ell\le n<e^{\ell+1}}
                   \frac{\Lambda(n)a_\phi(n)^2}{n^\sigma}\right)^2 
 \le\sum_{\ell\ge0}
       \left(\sum_{e^\ell\le n<e^{\ell+1}}\frac{\Lambda(n)}{n^\sigma}\right)
       \left(\sum_{e^\ell\le n<e^{\ell+1}}
                   \frac{\Lambda(n)|a_\phi(n)|^4}{n^\sigma}\right)
 \\
 \ll\sum_{n\ge2}\frac{\Lambda(n)|a_\phi(n)|^4}{n^\sigma}
       \le\sum_{n\ge2}\frac{\Lambda(n)(1+|a_\phi(n)|^8)}{n^\sigma}
       \ll\xi+\log t_\phi\ll\xi.
\end{multline}
In the last line we used \eqref{arith:eighth-prime-power-moment}
with \(\eta=1/\xi\) and \(\log t_\phi\le\xi\).
Combining \eqref{app:local-logderivative-expansion},
\eqref{app:local-gaussian-blocks}, and \eqref{app:local-block-cauchy}
proves \eqref{app:local-logderivative-norm}.

To estimate the prime sum, let
\[
 H(v)=e^{-v^2}\frac{(\sigma-1-iv)}{(\sigma-1+iv)}
       \frac{L(\sigma-iv,\phi\times\phi)}{L(\sigma+iv,\phi\times\phi)},
 \qquad \widehat H(y)=\int_\RR H(v)e^{-iyv}\,\mathrm dv.
\]
Logarithmic differentiation gives
\[
 \frac{H'(v)}{H(v)}
 =-2v-\frac{2i(\sigma-1)}{(\sigma-1)^2+v^2}
 -i\left(\frac{L'}{L}(\sigma-iv,\phi\times\phi)
        +\frac{L'}{L}(\sigma+iv,\phi\times\phi)\right).
\]
Since the two logarithmic derivatives are complex conjugates and
\(|H(v)|^2=e^{-2v^2}\), we obtain
\begin{equation}\label{app:local-derivative}
 -iH'(v)\overline{H(v)}=e^{-2v^2}
 \left(-2\Re\frac{L'}{L}(\sigma+iv,\phi\times\phi)
       -\frac{2(\sigma-1)}{(\sigma-1)^2+v^2}+2iv\right).
\end{equation}
Take absolute squares in \eqref{app:local-derivative}, divide by
\(|H(v)|^2=e^{-2v^2}\), and apply \((a+b)^2\le2a^2+2b^2\)
and \(|\Re z|\le|z|\). Integrating in \(v\) gives
\begin{equation}\label{app:local-derivative-norm}
 \begin{aligned}
 \|H'\|_2^2
 &\ll\int_\RR e^{-2v^2}
 \left(\left|\frac{L'}{L}(\sigma+iv,\phi\times\phi)\right|^2
       +v^2+\frac{(\sigma-1)^2}{((\sigma-1)^2+v^2)^2}\right)\,\mathrm dv\\
 &\ll\xi+1+\frac1{\sigma-1}\ll\xi.
 \end{aligned}
\end{equation}
Here we used \eqref{app:local-logderivative-norm},
\(\sigma-1=1/\xi\), and the identity
\[
 \int_\RR\frac{(\sigma-1)^2}{((\sigma-1)^2+v^2)^2}\,\mathrm dv
 =\frac1{\sigma-1}\int_\RR\frac{\mathrm du}{(1+u^2)^2}
 =\frac\pi{2(\sigma-1)}.
\]
Plancherel's formula, \(|H(v)|=e^{-v^2}\), and
\eqref{app:local-derivative-norm} now give
\begin{equation}\label{app:local-fourier-norms}
 \|\widehat H\|_2=\sqrt{2\pi}\|H\|_2\ll1,\qquad
 \|y\widehat H(y)\|_2=\sqrt{2\pi}\|H'\|_2\ll\sqrt\xi.
\end{equation}

We now prove the bound
\begin{equation}\label{app:local-correlation}
 \sum_{e^\xi\le n\le e^{\xi+1}}
 \frac{\Lambda(n)a_\phi(n)^2}{n}
 \ll1+\left|\int_\RR y\widehat H(y)
       \overline{\widehat H(y-\xi)}\,\mathrm dy\right|.
\end{equation}
The Fourier transforms of \(-iH'(v)\) and \(e^{i\xi v}H(v)\) are
\(y\widehat H(y)\) and \(\widehat H(y-\xi)\), respectively.
Plancherel's formula therefore gives
\begin{equation}\label{app:local-correlation-identity}
 \frac1{2\pi}\int_\RR y\widehat H(y)
       \overline{\widehat H(y-\xi)}\,\mathrm dy
 =\int_\RR -iH'(v)\overline{H(v)}e^{-i\xi v}\,\mathrm dv.
\end{equation}
Substituting \eqref{app:local-derivative} into the integral on the right,
expanding the logarithmic derivative using \eqref{app:local-rs-logderivative},
and applying \eqref{app:gaussian-transform}, we obtain
\begin{equation}\label{app:local-correlation-expansion}
 \begin{aligned}
 &\int_\RR -iH'(v)\overline{H(v)}e^{-i\xi v}\,\mathrm dv\\
 &\quad=\sqrt{\pi/2}\sum_{n\ge2}\frac{\Lambda(n)a_\phi(n)^2}{n^\sigma}
       \left(e^{-(\xi-\log n)^2/8}+e^{-(\xi+\log n)^2/8}\right)+O(1).
 \end{aligned}
\end{equation}
The error is uniform, since
\[
 \int_\RR e^{-2v^2}
 \left(\frac{2(\sigma-1)}{(\sigma-1)^2+v^2}+2|v|\right)\,\mathrm dv
 \le2\pi+1.
\]
For \(e^\xi\le n\le e^{\xi+1}\), we have
\(n^{-\sigma}\asymp n^{-1}\) and \(e^{-(\xi-\log n)^2/8}\ge e^{-1/8}\).
The coefficients are nonnegative, so
\begin{equation}\label{app:local-positive-window}
 \sum_{e^\xi\le n\le e^{\xi+1}}\frac{\Lambda(n)a_\phi(n)^2}{n}
 \ll\sum_{n\ge2}\frac{\Lambda(n)a_\phi(n)^2}{n^\sigma}
       e^{-(\xi-\log n)^2/8}.
\end{equation}
Combining \eqref{app:local-correlation-identity},
\eqref{app:local-correlation-expansion}, and \eqref{app:local-positive-window}
proves \eqref{app:local-correlation}.

To bound the integral in \eqref{app:local-correlation}, we first
estimate the positive tail of \(\widehat H\).
The substitution \(s=\sigma-iv\) gives
\[
 \widehat H(y)=\frac1i\int_{(\sigma)}
 e^{(s-\sigma)^2+(s-\sigma)y}\frac{s-1}{2\sigma-s-1}
 \frac{L(s,\phi\times\phi)}{L(2\sigma-s,\phi\times\phi)}\,\mathrm ds.
\]
Move the line to \(\Re s=1-\sigma\). The factor \(s-1\) cancels
the pole at \(s=1\), and the denominator is nonzero since
\(\Re(2\sigma-s)\ge\sigma>1\). On the new line the rational factor
is bounded by one, and \eqref{arith:kim-sarnak} gives
\(1/L(2\sigma-s,\phi\times\phi)\ll1\), since \(\Re(2\sigma-s)>2\).
The functional equation, Stirling's formula, and
\eqref{app:local-logarithm} give, for an absolute \(C>0\),
\[
 |L(1-\sigma+iv,\phi\times\phi)|
 \ll t_\phi^{2\sigma-1}(1+|v|)^4e^{C\sqrt\xi}.
\]
Consequently,
\begin{equation}\label{app:local-fourier-decay}
 |\widehat H(y)|\ll
 \exp\!\left(C\sqrt\xi-(2\sigma-1)(y-\log t_\phi)\right).
\end{equation}
The Gaussian justifies the shift and absorbs the polynomial factors.
Since \(\log t_\phi\le2\xi/3\),
\eqref{app:local-fourier-decay} implies
\begin{equation}\label{app:local-positive-tail}
 \left(\int_{3\xi/4}^\infty|y\widehat H(y)|^2\,\mathrm dy\right)^{1/2}
 \ll(1+\xi)e^{C\sqrt\xi-\xi/12}\ll1.
\end{equation}
For \(y<3\xi/4\), we have \(y-\xi<-\xi/4\). Splitting the
correlation at \(3\xi/4\), Cauchy--Schwarz together with
\eqref{app:local-fourier-norms} and \eqref{app:local-positive-tail} gives
\begin{equation}\label{app:local-correlation-bound}
 \begin{aligned}
 \left|\int_\RR y\widehat H(y)
       \overline{\widehat H(y-\xi)}\,\mathrm dy\right|
 &\le\|\widehat H\|_2
       \left(\int_{3\xi/4}^\infty|y\widehat H(y)|^2\,\mathrm dy\right)^{1/2}
       +\frac4\xi\|y\widehat H(y)\|_2^2\ll1.
 \end{aligned}
\end{equation}
Restricting the sum in \eqref{app:local-correlation} to primes and
applying \eqref{app:local-correlation-bound} proves
\eqref{app:local-prime-second}.
\end{proof}

Let \(F(s)\) denote either \(L(s+it,\Ad\phi)\), with
\(|t|\le t_\phi^{1/4}\), or \(L(s,\Ad\phi\times\phi_j)\), with
\(|t_j|\le t_\phi^{1/4}\). Let \(d\in\{3,6\}\) be its degree
and \(\mathfrak C\) its analytic conductor. We have
\[
 -\frac{F'}{F}(s)=\sum_{n\ge2}\frac{\Lambda_F(n)}{n^s},\qquad
 \log F(s)=\sum_{n\ge2}\frac{\Lambda_F(n)}{n^s\log n}
 \qquad(\Re s>1),
\]
where \(\Lambda_F(n)=0\) unless \(n\) is a prime power, and
\begin{equation}\label{app:euler-coefficients}
 \Lambda_F(p^m)=(\log p)
 \begin{cases}
  (a_\phi(p^m)^2-1)p^{-mit},&F(s)=L(s+it,\Ad\phi),\\
  (a_\phi(p^m)^2-1)a_{\phi_j}(p^m),&
       F(s)=L(s,\Ad\phi\times\phi_j).
 \end{cases}
\end{equation}
Both series converge absolutely by \eqref{arith:eighth-prime-power-moment} and
H\"older's inequality; the second series specifies the choice of
\(\log F\).

Put \(\sigma=1+1/\log\mathfrak C\). For integers \(\ell\ge0\), define
\[
 M_\ell=\sum_{e^\ell\le n<e^{\ell+1}}
                  \frac{|\Lambda_F(n)|}{n^\sigma},\qquad
 E_\ell(f)=\sum_{e^\ell\le p^m<e^{\ell+1}}
       \frac{(\log p)(1+|a_f(p^m)|^8)}{p^{m\sigma}},
\]
where \(f=\phi\) or \(\phi_j\).

\begin{lemma}\label{app:coefficient-moments}
The sums \(M_\ell\) satisfy
\begin{equation}\label{app:block-moment}
 \sum_{\ell\ge0}M_\ell^q\ll\log\mathfrak C,\qquad
 q=\begin{cases}4,&d=3,\\8/3,&d=6.\end{cases}
\end{equation}
If \(d=6\), then, for sufficiently large \(t_\phi\),
\begin{equation}\label{app:central-sixth-moment}
 \sum_{|\ell-\frac12\log\mathfrak C|\le(\log\mathfrak C)/20}M_\ell^6
 \ll\log\mathfrak C.
\end{equation}
\end{lemma}

\begin{proof}
Chebyshev's estimate and \eqref{arith:eighth-prime-power-moment},
with \(\eta=1/\log\mathfrak C\), give
\begin{equation}\label{app:block-eighth-moment}
 \sum_{e^\ell\le n<e^{\ell+1}}\frac{\Lambda(n)}{n^\sigma}\ll1,
 \qquad \sum_{\ell\ge0}E_\ell(f)\ll\log\mathfrak C.
\end{equation}
H\"older's inequality and \eqref{app:euler-coefficients} give
\[
 M_\ell\ll\begin{cases}
 E_\ell(\phi)^{1/4},&d=3,\\
 E_\ell(\phi)^{1/4}E_\ell(\phi_j)^{1/8},&d=6.
 \end{cases}
\]
Summing and applying H\"older with \eqref{app:block-eighth-moment} gives
\[
 \sum_{\ell\ge0}M_\ell^q\ll
 \begin{cases}
  \displaystyle\sum_\ell E_\ell(\phi),&d=3,\\[4pt]
  \displaystyle\left(\sum_\ell E_\ell(\phi)\right)^{2/3}
  \left(\sum_\ell E_\ell(\phi_j)\right)^{1/3},&d=6,
 \end{cases}
 \ll\log\mathfrak C.
\]
This proves \eqref{app:block-moment}.

Now suppose that \(d=6\). By \eqref{anal:conductor-six},
for sufficiently large \(t_\phi\),
\[
 \left|\ell-\tfrac12\log\mathfrak C\right|
 \le\frac{\log\mathfrak C}{20}
 \quad\Longrightarrow\quad
 \ell\ge\max\{2,\tfrac32\log t_\phi\}.
\]
By \eqref{arith:kim-sarnak}, prime powers \(p^m\) with \(m\ge2\)
contribute to \(M_\ell\) at most
\[
 \sum_{\substack{e^\ell\le p^m<e^{\ell+1}\\m\ge2}}
 \frac{6\log p}{p^{m(\sigma-21/64)}}
 \ll(1+\ell)^2e^{-11\ell/64}\ll e^{-\ell/8}
\]
since there are \(O((1+\ell)e^{\ell/2})\) such prime powers.
For the prime terms, H\"older's inequality with exponents \(6/5,24,8\)
and Lemma~\ref{app:local-second-moment}, with \(\xi=\ell\), give
\begin{align*}
 M_\ell
 &\ll\left(\sum_{e^\ell\le p<e^{\ell+1}}
             \frac{(1+|\lambda_\phi(p)|^2)\log p}{p}\right)^{5/6}
       E_\ell(\phi)^{1/24}E_\ell(\phi_j)^{1/8}+e^{-\ell/8}\\
 &\ll E_\ell(\phi)^{1/24}E_\ell(\phi_j)^{1/8}+e^{-\ell/8}.
\end{align*}
Here we split the factor \(|\lambda_\phi(p)^2-1|\) into
the powers \(5/6\) and \(1/6\), and use
\(|\lambda_\phi(p)^2-1|^4\ll1+|\lambda_\phi(p)|^8\).
Summing the sixth powers and applying H\"older with
\eqref{app:block-eighth-moment}, we obtain
\[
 \sum_{|\ell-\frac12\log\mathfrak C|\le(\log\mathfrak C)/20}M_\ell^6
 \ll\left(\sum_\ell E_\ell(\phi)\right)^{1/4}
       \left(\sum_\ell E_\ell(\phi_j)\right)^{3/4}+1
 \ll\log\mathfrak C.
\]
This proves \eqref{app:central-sixth-moment}.
\end{proof}

\subsection{An integral representation and Fourier estimates}
\label{app:fourier-analysis}

\begin{lemma}\label{app:fourier-estimates}
With \(q\) as in \eqref{app:block-moment}, there is a smooth,
rapidly decreasing function \(U\), with Fourier
transform \(\widehat U(\xi)=\int_{\RR}U(v)e^{-iv\xi}\,\mathrm dv\), such that
\begin{equation}\label{app:sampling}
 \frac{|F(1/2)|}{\mathfrak C^{1/4}}
 \ll\frac1{\log\mathfrak C}
 \left(1+\sum_{\pm}\sum_{n\ge2}\frac{|\Lambda_F(n)|}{n^\sigma}
       \left|\widehat U\left(\pm\log n-\tfrac12\log\mathfrak C\right)\right|
       \right).
\end{equation}
Moreover,
\begin{equation}\label{app:fourier-global}
 \int_{\RR}(|\widehat U(\xi)|^2+|\widehat U'(\xi)|^2)\,\mathrm d\xi
 \ll1,
\end{equation}
and, for every \(R\ge1\),
\begin{equation}\label{app:fourier-shell}
 \left(\int_{R/2\le|\xi|\le3R}
       (|\widehat U(\xi)|^2+|\widehat U'(\xi)|^2)
       \,\mathrm d\xi\right)^{1/2}
 \ll(\log\mathfrak C)^{1/q}R^{-1/2-1/q}.
\end{equation}
\end{lemma}

\begin{proof}
The gamma factor is
\(\gamma(s)=\prod_{r=1}^d\Gamma_{\RR}(s+\mu_r)\), where the parameters are
\[
 \{\mu_1,\ldots,\mu_d\}=\begin{cases}
  \{it,i(t+2t_\phi),i(t-2t_\phi)\},&d=3,\\
  \{\varepsilon_j+i(2kt_\phi\pm t_j):k=-1,0,1\},&d=6.
 \end{cases}
\]
Here \(\varepsilon_j=0\) or \(1\) according as \(\phi_j\) is even or odd,
and \(\mathfrak C=\prod_{r=1}^d(3+|\Im\mu_r|)\).
Write \(F^*(s)=\overline{F(\bar s)}\) and
\(\gamma^*(s)=\overline{\gamma(\bar s)}\).
The completed function \(\gamma(s)F(s)\) is entire and satisfies
\(\gamma(s)F(s)=\epsilon_F\gamma^*(1-s)F^*(1-s)\), with
\(|\epsilon_F|=1\).

Consider
\[
 G(s)=\frac{\gamma(s)F(s)}{F^*(2\sigma-s)F(2\sigma-1+s)}.
\]
Both denominator factors are nonzero in
\(1-\sigma\le\Re s\le\sigma\), and the functional equation of $F$ gives
\(G(s)=\epsilon_F\overline{G(1-\bar s)}\).
Define 
\[I=\frac1{2\pi i}\int_{(\sigma)}G(s)e^{(s-1/2)^2}
       \frac{\mathrm ds}{s-1/2}.
\]
Moving the line of integration from \(\sigma\) to \(1-\sigma\),
we obtain
\begin{equation}\label{app:quotient-contour}
 \frac{\gamma(1/2)F(1/2)}{|F(2\sigma-1/2)|^2}
 =I+\epsilon_F\overline I.
\end{equation}
Writing \(s=\sigma+iv\) in the integral defining \(I\), and using
\eqref{app:quotient-contour}, we obtain
\begin{equation}\label{app:oscillatory-integral}
 \frac{|F(1/2)|}{\mathfrak C^{1/4}}
 \ll\left|\int_{\RR}\mathfrak C^{iv/2}V(v)\omega(v)\,\mathrm dv\right|,
 \qquad |\omega(v)|=1.
\end{equation}
Here
\[
 \omega(v)=\frac{F(\sigma+iv)}{\overline{F(\sigma+iv)}},\qquad
 V(v)=\frac{\mathfrak C^{-iv/2}\gamma(\sigma+iv)
                 e^{(\sigma-1/2+iv)^2}}
 {\mathfrak C^{1/4}\gamma(1/2)(\sigma-1/2+iv)F(3\sigma-1+iv)}.
\]
By \eqref{arith:kim-sarnak},
\(|\Lambda_F(n)|\le6\Lambda(n)n^{21/64}\). The Euler product and
the Dirichlet series for \(F'/F\) therefore give
\(|F(2\sigma-1/2)|\ll1\), as used in \eqref{app:oscillatory-integral}, and
\[
 \left|\frac1{F(3\sigma-1+iv)}\right|
 +\left|\frac{F'}F(3\sigma-1+iv)\right|\ll1.
\]

We next prove that, for every fixed \(A>0\),
\begin{equation}\label{app:gamma-weight}
 |V(v)|+|V'(v)|\ll_A(1+|v|)^{-A}.
\end{equation}
Stirling's formula gives
\[
 \left|\frac{\Gamma_{\RR}(\sigma+\mu_r+iv)}
 {\Gamma_{\RR}(1/2+\mu_r)}\right|
 \ll(3+|\Im\mu_r|)^{(\sigma-1/2)/2}(3+|v|)^{O(1)}e^{\pi|v|/4}.
\]
Multiplying over \(r\) and using
\(\mathfrak C^{(\sigma-1/2)/2}=e^{1/2}\mathfrak C^{1/4}\) and
\(|\sigma-1/2+iv|\ge1/2\) in the definition of \(V\), we obtain
\begin{equation}\label{app:weight-size}
 |V(v)|\ll(3+|v|)^{O(1)}e^{-v^2+\pi d|v|/4}.
\end{equation}
For the derivative, Stirling's formula also gives
\begin{align*}
 \frac{\gamma'}\gamma(\sigma+iv)
 &=\frac12\sum_{r=1}^d\log(3+|\Im\mu_r+v|)+O(1)
 =\frac12\log\mathfrak C+O(1+\log(3+|v|)).
\end{align*}
Logarithmic differentiation and the bound for \(F'/F\) give
\begin{equation}\label{app:weight-derivative}
 \begin{aligned}
 \frac{V'(v)}{V(v)}
 &=-\frac i2\log\mathfrak C
   +i\frac{\gamma'}\gamma(\sigma+iv)+2i(\sigma-1/2+iv)\\
 &\quad-\frac i{\sigma-1/2+iv}
   -i\frac{F'}F(3\sigma-1+iv)=O(1+|v|).
 \end{aligned}
\end{equation}
Combining \eqref{app:weight-size} and \eqref{app:weight-derivative}
proves \eqref{app:gamma-weight}.

For every unit interval \(J\) and \(R\ge1\),
\begin{equation}\label{app:block-increment}
 \|\omega(\cdot+1/R)-\omega\|_{L^2(J)}
 \ll\left(\sum_{\ell\ge0}M_\ell^2
       \min\{R^{-1},(1+\ell)^{-1}\}^2\right)^{1/2}
 \ll(\log\mathfrak C)^{1/q}R^{-1/2-1/q}.
\end{equation}
Since \(\omega(v)=\exp(2i\Im\log F(\sigma+iv))\),
\[
 |\omega(v+1/R)-\omega(v)|
 \le2\left|\sum_{n\ge2}\frac{\Lambda_F(n)}{n^\sigma\log n}
       (e^{-i\log n/R}-1)e^{-iv\log n}\right|.
\]
On \(e^\ell\le n<e^{\ell+1}\), the sum of the absolute values of
these coefficients is
\(\ll M_\ell\min\{R^{-1},(1+\ell)^{-1}\}\).
Majorize the characteristic function of \(J\) by a constant
multiple of \(e^{-(v-v_0)^2}\), where \(v_0\) is its midpoint,
and expand the square. For
\(e^\ell\le n<e^{\ell+1}\) and \(e^k\le m<e^{k+1}\), with
\(\ell,k\in\ZZ_{\ge0}\), a change of variable in
\eqref{app:gaussian-transform} gives
\[
 \left|\int_{\RR}e^{-(v-v_0)^2}e^{iv\log(m/n)}\,\mathrm dv\right|
 =\sqrt\pi e^{-(\log(m/n))^2/4}\ll e^{-c(\ell-k)^2}.
\]
Cauchy--Schwarz and \(\sum_k e^{-c(\ell-k)^2}\ll1\) prove the
first inequality in \eqref{app:block-increment}. For the second, apply
\eqref{app:block-moment} to \(1+\ell\le R\) and then to
\(2^rR<1+\ell\le2^{r+1}R\), \(r\in\ZZ_{\ge0}\).
The contributions in norm are at most
\((\log\mathfrak C)^{1/q}R^{-1/2-1/q}\) and
\((\log\mathfrak C)^{1/q}(2^rR)^{-1/2-1/q}\), respectively.

Let \(U(v)=V(v)\omega(v)\).
Plancherel's formula and \eqref{app:gamma-weight} give
\[
 \int_{\RR}(|\widehat U(\xi)|^2+|\widehat U'(\xi)|^2)\,\mathrm d\xi
 =2\pi\int_{\RR}(1+v^2)|V(v)|^2\,\mathrm dv\ll1,
\]
which proves \eqref{app:fourier-global}.
To estimate the integral over \(R/2\le|\xi|\le3R\), use
\[
 \widehat{U(\cdot+1/R)-U}(\xi)
 =(e^{i\xi/R}-1)\widehat U(\xi),\qquad
 |e^{i\xi/R}-1|\gg1\quad(R/2\le|\xi|\le3R).
\]
Apply \eqref{app:block-increment} on successive unit intervals,
using \eqref{app:gamma-weight} for the factors \(V\) and \(vV\).
Their differences at \(v+1/R\) and \(v\) contribute \(O(R^{-1})\)
in \(L^2\). Plancherel's formula applied to \(U\) and \(vU\)
therefore proves \eqref{app:fourier-shell}.

It remains to prove \eqref{app:sampling}.
By the Dirichlet series for \(F'/F\),
\[
 \omega'(v)=-i\omega(v)\sum_{n\ge2}
 \frac{\Lambda_F(n)e^{-iv\log n}
        +\overline{\Lambda_F(n)}e^{iv\log n}}{n^\sigma}.
\]
Integration by parts and \(\|V'\|_1\ll1\) from
\eqref{app:gamma-weight} give
\begin{equation}\label{app:integration-by-parts}
 \int_{\RR}\mathfrak C^{iv/2}U(v)\,\mathrm dv
 =-\frac2{i\log\mathfrak C}
   \int_{\RR}\mathfrak C^{iv/2}V(v)\omega'(v)\,\mathrm dv
   +O((\log\mathfrak C)^{-1}).
\end{equation}
Insert the series for \(\omega'\) into \eqref{app:integration-by-parts}.
The two exponentials give \(\widehat U\) at
\(\pm\log n-\tfrac12\log\mathfrak C\).
Taking absolute values and using \eqref{app:oscillatory-integral}
proves \eqref{app:sampling} and completes the proof.
\end{proof}

\subsection{Proof of the weak subconvexity bounds}
\label{app:final-bounds}

For \(U\) as in Lemma~\ref{app:fourier-estimates}, put
\(J_{\ell,\pm}=\pm[\ell,\ell+1]-\frac12\log\mathfrak C\).
These intervals have disjoint interiors for each fixed sign.
The elementary inequality
\[
 \sup_{\xi\in J_{\ell,\pm}}|\widehat U(\xi)|^2
 \ll\int_{J_{\ell,\pm}}
          (|\widehat U|^2+|\widehat U'|^2)\,\mathrm d\xi
\]
and Cauchy--Schwarz give, for every set \(\mathcal J\) of
nonnegative integers,
\begin{equation}\label{app:sampled-blocks}
 \begin{split}
 &\sum_{\ell\in\mathcal J}\sum_{e^\ell\le n<e^{\ell+1}}
 \frac{|\Lambda_F(n)|}{n^\sigma}
 \left|\widehat U\left(\pm\log n-\tfrac12\log\mathfrak C\right)\right|\\
 &\qquad\ll\left(\sum_{\ell\in\mathcal J}M_\ell^2\right)^{1/2}
 \left(\int_{\bigcup_{\ell\in\mathcal J}J_{\ell,\pm}}
       (|\widehat U|^2+|\widehat U'|^2)\,\mathrm d\xi\right)^{1/2}.
 \end{split}
\end{equation}
First take \(F(s)=L(s+it,\Ad\phi)\) and split the sum in
\eqref{app:sampling} according as
\[
 \left|\pm\log n-\tfrac12\log\mathfrak C\right|\le W
 \quad\text{or}\quad
 R<\left|\pm\log n-\tfrac12\log\mathfrak C\right|\le2R,
\]
where \(W=(\log\mathfrak C)^{1/3}\) and \(R=2^rW\), \(r\in\ZZ_{\ge0}\).
The first range meets \(O(W)\) of the intervals \(J_{\ell,\pm}\),
and each subsequent range meets \(O(R)\) of them.
H\"older's inequality and \eqref{app:block-moment} with \(q=4\) give
\[
 \left(\sum_{\ell\in\mathcal J}M_\ell^2\right)^{1/2}
 \ll(\log\mathfrak C)^{1/4}|\mathcal J|^{1/4}
\]
for every finite set \(\mathcal J\) of nonnegative integers.
For \(R\ge W\ge2\), the corresponding intervals \(J_{\ell,\pm}\)
lie in \(R/2\le|\xi|\le3R\).
Using \eqref{app:fourier-global}, \eqref{app:fourier-shell}, and
\eqref{app:sampled-blocks} in \eqref{app:sampling}, we obtain
\begin{align*}
 \frac{|L(1/2+it,\Ad\phi)|}{\mathfrak C^{1/4}}
 &\ll (\log\mathfrak C)^{-1}
       +(\log\mathfrak C)^{-3/4}W^{1/4}
       +\sum_{r\ge0}(\log\mathfrak C)^{-1/2}(2^rW)^{-1/2}\\
 &\ll (\log\mathfrak C)^{-2/3}.
\end{align*}
This proves \eqref{eq:WS3} with \(\delta_3=2/3\).

Repeat the decomposition of \eqref{app:sampling} with
\(F(s)=L(s,\Ad\phi\times\phi_j)\) and \(W=(\log\mathfrak C)^{3/7}\).
For sufficiently large \(t_\phi\), only the plus sign contributes
when \(|\pm\log n-\tfrac12\log\mathfrak C|\le W\), and the
corresponding indices satisfy
\(\left|\ell-\tfrac12\log\mathfrak C\right|
\le W+1\le(\log\mathfrak C)/20\).
Equations \eqref{app:central-sixth-moment},
\eqref{app:fourier-global}, and \eqref{app:sampled-blocks} bound
the contribution of this range to \eqref{app:sampling} by
\begin{equation}\label{app:near-frequency}
 (\log\mathfrak C)^{-1}(\log\mathfrak C)^{1/6}W^{1/3}
 = (\log\mathfrak C)^{-29/42}.
\end{equation}
For \(W\le R\le(\log\mathfrak C)/100\), every contributing
index satisfies
\[
 \left|\ell-\tfrac12\log\mathfrak C\right|
 \le2R+1\le\frac{\log\mathfrak C}{20}.
\]
By \eqref{app:central-sixth-moment}, \eqref{app:fourier-shell} with
\(q=8/3\), and \eqref{app:sampled-blocks}, the contribution is
\begin{equation}\label{app:middle-frequencies}
 \ll(\log\mathfrak C)^{-1}
       (\log\mathfrak C)^{1/6}R^{1/3}
       (\log\mathfrak C)^{3/8}R^{-7/8}
 = (\log\mathfrak C)^{-11/24}R^{-13/24}.
\end{equation}
For \(R>(\log\mathfrak C)/100\), use
\eqref{app:block-moment} instead of \eqref{app:central-sixth-moment}.
The contribution is then
\begin{equation}\label{app:far-frequencies}
 \ll(\log\mathfrak C)^{-1}
       (\log\mathfrak C)^{3/8}R^{1/8}
       (\log\mathfrak C)^{3/8}R^{-7/8}
 = (\log\mathfrak C)^{-1/4}R^{-3/4}.
\end{equation}
Combining \eqref{app:sampling} and
\eqref{app:near-frequency}--\eqref{app:far-frequencies}, and summing
over \(R=2^rW\), we obtain
\begin{align*}
 \frac{|L(1/2,\Ad\phi\times\phi_j)|}{\mathfrak C^{1/4}}
 &\ll (\log\mathfrak C)^{-5/6}W^{1/3}
     +(\log\mathfrak C)^{-11/24}W^{-13/24}+(\log\mathfrak C)^{-1}\\
 &\ll (\log\mathfrak C)^{-29/42}.
\end{align*}
This proves \eqref{eq:WS6} with \(\delta_6=29/42\) and completes the proof of
Lemma~\ref{lem:weak-subconvexity}.

\begingroup
\renewcommand{\addcontentsline}[3]{}
\section*{Acknowledgements}
The author is grateful to Valentin Blomer, Dorian Goldfeld,
Roman Holowinsky, Jianya Liu, Paul Nelson, Ze\'ev Rudnick,
Peter Sarnak, and Kannan Soundararajan for their helpful correspondence,
comments, and encouragement.

\section*{Declaration of AI use}
AI was used to assist with mathematical research and manuscript
preparation, including exploring proof strategies, checking
calculations, and revising the exposition. The author takes full
responsibility for the content and mathematical correctness of
the paper.

\endgroup


\begin{thebibliography}{99}

\bibitem{BHMWW}
A.~Bisain, P.~Humphries, A.~Mandelshtam, N.~Walsh, and X.~Wang,
\emph{Subconvexity implies effective quantum unique ergodicity for
Hecke--Maass cusp forms on $\SL_2(\ZZ)\backslash\SL_2(\RR)$},
Essent. Number Theory \textbf{3} (2024), no.~1, 101--144.

\bibitem{BlomerRankin}
V.~Blomer,
\emph{Rankin--Selberg $L$-functions on the critical line},
Manuscripta Math. \textbf{117} (2005), no.~2, 111--133.

\bibitem{GelbartJacquet}
S.~Gelbart and H.~Jacquet,
\emph{A relation between automorphic representations of $\GL(2)$ and
$\GL(3)$},
Ann. Sci. \'Ecole Norm. Sup. (4) \textbf{11} (1978), no.~4, 471--542.

\bibitem{HL}
J.~Hoffstein and P.~Lockhart,
\emph{Coefficients of Maass forms and the Siegel zero},
Ann. of Math. (2) \textbf{140} (1994), 161--181.
With an appendix by Dorian Goldfeld, Hoffstein, and Daniel Lieman.

\bibitem{HoloShift}
R.~Holowinsky,
\emph{A sieve method for shifted convolution sums},
Duke Math. J. \textbf{146} (2009), 401--448.

\bibitem{HoloMass}
R.~Holowinsky,
\emph{Sieving for mass equidistribution},
Ann. of Math. (2) \textbf{172} (2010), no.~2, 1499--1516.

\bibitem{HS}
R.~Holowinsky and K.~Soundararajan,
\emph{Mass equidistribution for Hecke eigenforms},
Ann. of Math. (2) \textbf{172} (2010), 1517--1528.

\bibitem{HuangDecor}
B.~Huang,
\emph{Effective decorrelation of Hecke eigenforms},
Trans. Amer. Math. Soc. \textbf{377} (2024), no.~9, 6669--6693.

\bibitem{IwaniecSpectral}
H.~Iwaniec,
\emph{Introduction to the spectral theory of automorphic forms},
Biblioteca de la Revista Matem\'atica Iberoamericana,
Revista Matem\'atica Iberoamericana, Madrid, 1995.

\bibitem{IwaniecKowalski}
H.~Iwaniec and E.~Kowalski,
\emph{Analytic number theory},
American Mathematical Society Colloquium Publications, vol.~53,
American Mathematical Society, Providence, RI, 2004.

\bibitem{IwaniecSarnak}
H.~Iwaniec and P.~Sarnak,
\emph{$L^\infty$ norms of eigenfunctions of arithmetic surfaces},
Ann. of Math. (2) \textbf{141} (1995), 301--320.

\bibitem{JakobsonEis}
D.~Jakobson,
\emph{Quantum unique ergodicity for Eisenstein series on
$\mathrm{PSL}_2(\ZZ)\backslash\mathrm{PSL}_2(\RR)$},
Ann. Inst. Fourier (Grenoble) \textbf{44} (1994), no.~5, 1477--1504.

\bibitem{KimSym4}
H.~H.~Kim,
\emph{Functoriality for the exterior square of $\GL_4$ and the symmetric
fourth of $\GL_2$},
J. Amer. Math. Soc. \textbf{16} (2003), 139--183.
With appendices by Dinakar Ramakrishnan and by Kim and Peter Sarnak.

\bibitem{KimShahidiCusp}
H.~H.~Kim and F.~Shahidi,
\emph{Cuspidality of symmetric powers with applications},
Duke Math. J. \textbf{112} (2002), 177--197.

\bibitem{LLYJNT}
Y.-K.~Lau, J.~Liu, and Y.~Ye,
\emph{Subconvexity bounds for Rankin--Selberg $L$-functions for
congruence subgroups},
J. Number Theory \textbf{121} (2006), no.~2, 204--223.

\bibitem{LLYIMRP}
Y.-K.~Lau, J.~Liu, and Y.~Ye,
\emph{A new bound $K^{2/3+\varepsilon}$ for Rankin--Selberg
$L$-functions for Hecke congruence subgroups},
Int. Math. Res. Pap. \textbf{2006} (2006), Art.~ID~35090.

\bibitem{LMR}
S.~Lester, K.~Matom\"aki, and M.~Radziwi{\l}{\l},
\emph{Small scale distribution of zeros and mass of modular forms},
J. Eur. Math. Soc. (JEMS) \textbf{20} (2018), no.~7, 1595--1627.

\bibitem{Lindenstrauss}
E.~Lindenstrauss,
\emph{Invariant measures and arithmetic quantum unique ergodicity},
Ann. of Math. (2) \textbf{163} (2006), 165--219.

\bibitem{LiuYe}
J.~Liu and Y.~Ye,
\emph{Subconvexity for Rankin--Selberg $L$-functions of Maass forms},
Geom. Funct. Anal. \textbf{12} (2002), no.~6, 1296--1323.

\bibitem{LuoSarnakEis}
W.~Luo and P.~Sarnak,
\emph{Quantum ergodicity of eigenfunctions on
$\mathrm{PSL}_2(\ZZ)\backslash\HH^2$},
Publ. Math. Inst. Hautes \'Etudes Sci. \textbf{81} (1995), 207--237.

\bibitem{MarshallMass}
S.~Marshall,
\emph{Mass equidistribution for automorphic forms of cohomological
type on $\GL_2$},
J. Amer. Math. Soc. \textbf{24} (2011), no.~4, 1051--1103.
\emph{Erratum},
J. Amer. Math. Soc. \textbf{25} (2012), no.~2, 615--616.

\bibitem{NelsonLevel}
P.~D.~Nelson,
\emph{Equidistribution of cusp forms in the level aspect},
Duke Math. J. \textbf{160} (2011), no.~3, 467--501.

\bibitem{NelsonHilbert}
P.~D.~Nelson,
\emph{Mass equidistribution of Hilbert modular eigenforms},
Ramanujan J. \textbf{27} (2012), no.~2, 235--284.

\bibitem{NelsonLocal}
P.~D.~Nelson,
\emph{Soft bounds for local triple products and the subconvexity-QUE
implication for $\GL_2$},
Mathematika \textbf{71} (2025), no.~4, Art.~e70053.

\bibitem{NPS}
P.~D.~Nelson, A.~Pitale, and A.~Saha,
\emph{Bounds for Rankin--Selberg integrals and quantum unique
ergodicity for powerful levels},
J. Amer. Math. Soc. \textbf{27} (2014), no.~1, 147--191.

\bibitem{DLMF}
NIST,
\emph{Digital Library of Mathematical Functions},
Release~1.2.8 (2026), \url{https://dlmf.nist.gov/}.

\bibitem{RamakrishnanWang}
D.~Ramakrishnan and S.~Wang,
\emph{A cuspidality criterion for the functorial product on
$\GL(2)\times\GL(3)$ with a cohomological application},
Int. Math. Res. Not. (2004), no.~27, 1355--1394.

\bibitem{RudnickSarnak}
Z.~Rudnick and P.~Sarnak,
\emph{The behaviour of eigenstates of arithmetic hyperbolic manifolds},
Comm. Math. Phys. \textbf{161} (1994), no.~1, 195--213.

\bibitem{SarnakCM}
P.~Sarnak,
\emph{Estimates for Rankin--Selberg $L$-functions and quantum unique
ergodicity},
J. Funct. Anal. \textbf{184} (2001), no.~2, 419--453.

\bibitem{SarnakSurvey}
P.~Sarnak,
\emph{Recent progress on the quantum unique ergodicity conjecture},
Bull. Amer. Math. Soc. \textbf{48} (2011), no.~2, 211--228.

\bibitem{SoundQUE}
K.~Soundararajan,
\emph{Quantum unique ergodicity for $\SL_2(\ZZ)\backslash\HH$},
Ann. of Math. (2) \textbf{172} (2010), 1529--1538.

\bibitem{SoundWeak}
K.~Soundararajan,
\emph{Weak subconvexity for central values of $L$-functions},
Ann. of Math. (2) \textbf{172} (2010), no.~2, 1469--1498.

\bibitem{ST}
K.~Soundararajan and J.~Thorner,
\emph{Weak subconvexity without a Ramanujan hypothesis},
Duke Math. J. \textbf{168} (2019), 1231--1268.
With an appendix by Farrell Brumley.

\bibitem{ThornerQUE}
J.~Thorner,
\emph{Effective quantum unique ergodicity for Hecke--Maass newforms
and Landau--Siegel zeros},
Q. J. Math. \textbf{73} (2022), no.~3, 1089--1102.

\bibitem{ThornerEffectiveQUE}
J.~Thorner,
\emph{Effective quantum unique ergodicity for
$\mathrm{PSL}_2(\ZZ)\backslash\HH$},
\href{https://hexagonmath.org/abs/2612.02139v1}{Hexagon:2612.02139v1} (2026).

\bibitem{Watson}
T.~C.~Watson,
\emph{Rankin triple products and quantum chaos},
Ph.D. thesis, Princeton University, 2002.
\href{https://arxiv.org/abs/0810.0425}{arXiv:0810.0425}.

\bibitem{Wattanawanichkul}
N.~Wattanawanichkul,
\emph{Effective correlation and decorrelation for newforms, and weak
subconvexity for $L$-functions with an appendix by Jesse Thorner},
Math. Z. \textbf{313} (2026), no.~2, Paper No.~23.

\bibitem{ZenzEffectiveQUE}
P.~Zenz,
\emph{Effective quantum unique ergodicity for Hecke--Maass cusp forms},
preprint (2026).


\end{thebibliography}
\end{document}